\documentclass[10pt]{article}
\usepackage[hmargin=0.85in,vmargin=0.7in]{geometry}
\usepackage{amsmath,amssymb,amsthm}
\usepackage{mathtools}
\usepackage{booktabs}
\usepackage{multirow}
\usepackage{float}
\usepackage{threeparttable}
\usepackage{graphicx}
\usepackage{xcolor}
\usepackage{enumitem}
\usepackage[numbers,sort&compress]{natbib}
\usepackage{tikz}
\usepackage{microtype}
\usepackage[font=footnotesize]{caption}
\usepackage{titlesec}

\titlespacing*{\section}{0pt}{9pt plus 2pt minus 2pt}{4pt}
\titlespacing*{\subsection}{0pt}{7pt plus 2pt minus 2pt}{3pt}
\AtBeginDocument{\setlength{\abovedisplayskip}{5pt plus 2pt minus 2pt}\setlength{\belowdisplayskip}{5pt plus 2pt minus 2pt}\setlength{\abovedisplayshortskip}{2pt plus 2pt}\setlength{\belowdisplayshortskip}{4pt plus 2pt minus 2pt}}
\usepackage{hyperref}
\hypersetup{colorlinks=true,linkcolor=blue!50!black,citecolor=blue!50!black,urlcolor=blue!50!black}

\theoremstyle{plain}
\newtheorem{theorem}{Theorem}[section]
\newtheorem{proposition}[theorem]{Proposition}

\theoremstyle{definition}

\newtheorem{example}[theorem]{Example}
\theoremstyle{remark}

\numberwithin{equation}{section}

\newcommand{\Z}{\mathbb{Z}}
\newcommand{\R}{\mathbb{R}}
\newcommand{\kk}{\Bbbk}
\newcommand{\lk}{\operatorname{lk}}
\newcommand{\dl}{\operatorname{del}}
\newcommand{\st}{\operatorname{st}}

\newcommand{\Del}{\operatorname{Del}}

\makeatletter
\newcommand{\extlabel}[2]{\@namedef{r@#1}{{#2}{1}{}{Doc-Start}{}}}
\makeatother
\extlabel{tab:ablation}{S3}
\extlabel{tab:element_categories}{S2}
\extlabel{tab:method_data}{S1}

\title{Commutative algebra decodes the structural origins of gas adsorption and diffusion in porous materials}

\author{
Caleb Simiyu Khaemba$^{1}$,
Kaiyue He$^{1}$,
Chun-Long Chen$^{2}$%
\thanks{Corresponding author: chunlong.chen@pnnl.gov},
Guo-Wei Wei$^{1,3}$\thanks{Corresponding author: guowei.wei@uga.edu}
\\[5pt]
\small $^{1}$Department of Mathematics, University of Georgia,
Athens, GA 30602, USA.
\\
\small
$^{2}$Physical Sciences Division, Pacific Northwest National Laboratory,
Richland, Washington 99354, USA.\\  
\small $^{3}$Department of Biochemistry and Molecular Biology,
University of Georgia, Athens, GA 30602, USA.
}
\date{\today}

\begin{document}
\maketitle

\begin{abstract}
In a porous framework, gas is held by the atoms that line the pores and moves through the windows that join the cages. Here we assign every atom a mathematically defined role in forming these features, by applying the localized persistent commutative algebra of He, Suwayyid and Wei to the atoms of periodic frameworks. Three objects describe each atom as a building block: the deletion, the framework without it; the link, its interface with neighboring atoms; and the attachment, the way it is joined back into the framework. The link recovers the coordination number of most metal sites, and the attachment specifies what coordination leaves undetermined: whether an atom bridges fragments, closes a ring or completes the wall of a cage. Resolved by element and combined with the connectivity of the pore channels across unit cells, the three objects predict, from the crystal structure alone, adsorption in metal--organic frameworks (MOFs), porous polymer networks and zeolites, and diffusion in MOFs, matching or exceeding reported descriptor and pretrained models for most of the gases studied. In MOFs, adsorption is predicted first by which elements form the nodes and linkers and then by the closed shells of atoms that enclose narrow cages, and the attachment improves this prediction most for carbon dioxide. The diffusion of oxygen and nitrogen is predicted nearly independently of the elements, by the loops of atoms that frame rings and windows and by the way the channels connect. Each prediction can be traced to parts of a framework that design can change.
\end{abstract}

\section{Introduction}\label{sec:introduction}
Metal--organic frameworks (MOFs) are crystalline porous materials assembled from metal nodes and organic linkers, and the choice of these building units allows extensive control over pore size, pore chemistry and architecture \cite{furukawa2013,li2009,horike2009}. This control has driven their study for hydrogen and methane storage, carbon dioxide capture, gas separation and catalysis \cite{li2009,mason2014,sharp2021}. Two physical processes govern the performance of such a material. Adsorption determines how much gas is held: the Henry constant measures the affinity of the pores for a molecule in the limit of low pressure, and the uptake measures the amount adsorbed at a given pressure. Diffusion determines how fast the gas moves, as expressed by the self diffusion coefficient of a molecule inside the pores. The two processes draw on different parts of the structure. A molecule is adsorbed where it interacts with the node and linker atoms that line a pore, whereas its mobility is limited by the narrowest openings along its path, such as the windows that connect cages, and by the way the pores join into channels \cite{li2009,krishna2012,sharp2021}. Zeolites and porous polymer networks show the same distinction \cite{perezbotella2022,martin2014}. Designing a material for gas storage or separation therefore requires identifying the atoms, and the features of the pore space, that govern each property.

Experiment and simulation have established much of this picture for individual materials. Neutron diffraction locates preferential binding sites near exposed metal centers, and functional groups and framework flexibility change the mechanism and the capacity of adsorption \cite{horike2009,wu2009,mason2014,mcdonald2015,mason2015}. Grand canonical Monte Carlo and molecular dynamics simulations compute adsorption equilibria and transport from a model of the interactions \cite{dubbeldam2016,jablonka2020}, and they have screened large libraries of hypothetical and experimental structures \cite{wilmer2012,simon2015}, supported by Zeo++ for the geometric analysis of pores and by curated collections such as CoRE MOF \cite{willems2012zeo,chung2019core}. These simulations depend on the chosen force field and structural model, and their cost limits repeated screening over many gases and operating conditions \cite{dubbeldam2016,jablonka2020}. Both limits motivate models that predict properties directly from the crystal structure.

Machine learning now provides such models \cite{jablonka2020}. Conventional descriptors summarize a structure by composition, pore dimensions and surface area, and crystal graph neural networks learn from atomic environments and their connectivity \cite{xie2018cgcnn}. More recent architectures enrich the input. MOFTransformer and PMTransformer combine atom graphs with energy grids computed from a force field and are pretrained on large libraries of hypothetical structures \cite{kang2023transformer,park2023}, a transformer pretrained on structures in three dimensions predicts gas uptake over a range of gases, temperatures and pressures \cite{wang2024unimof}, and the interaction topological transformer (ITT), built on interaction topology theory, joins structural, elemental, atomic and interaction information in one architecture \cite{chen2026itt}. Benchmarks now cover oxygen and nitrogen adsorption and diffusion in MOFs, carbon dioxide adsorption, methane storage in porous polymer networks and hydrogen adsorption in zeolites \cite{orhan2022,park2023,martin2014,sun2021}. The accuracy of these models shows how much of each property can be read from the crystal structure. It leaves open the question that underlies design, namely which atoms and which features of the pore space determine each property, and this question is difficult to answer when the input blends the structure with force field energies or pretrained embeddings.

Topology describes a porous solid in terms close to its chemistry: connected fragments, rings and windows, and enclosed cavities, followed over a range of lengths. Persistent homology has been used to compare pore geometries, to predict adsorption and to trace predictions to particular channels and voids \cite{lee2017similarity,krishnapriyan2020,krishnapriyan2021}. Category specific topological learning (CSTL) resolves these features by groups of chemical elements \cite{chen2025cstl}, category specific commutative algebra (CSCA) adds the combinatorics of faces and facets by way of the Stanley--Reisner ring \cite{khaemba2026csca}, persistent Mayer homology characterizes the coordination environments of the metals \cite{khaemba2026pmh}, and ITT encodes the interactions among groups of atoms \cite{chen2026itt}. These invariants describe a structure as a whole. They enumerate rings and cavities but do not specify the role of an individual atom in forming them.

The chemistry of a porous solid, however, is governed by local atomic environments: an exposed metal center of a node binds gas, the coordinating atoms, backbone and functional groups of a linker line the pore walls, and particular atoms frame the windows that a molecule must cross. Conventional analyses capture parts of this chemistry. Coordination analysis assigns to a metal its shell of bonded atoms \cite{pan2021}, and pore analysis reports the diameters of the largest cavity and of the limiting window together with the dimensionality of the channel system \cite{willems2012zeo}. Neither states how a given atom is built into the rings, windows and cage walls around it. Two questions therefore remain open. The first concerns the role of the individual atom. A loop of neighbors around one atom may remain open in the rest of the structure, whereas the same loop around another atom is capped by further atoms, which places that atom on the wall of an enclosed cage; the coordination environment, like any count restricted to the neighbors, is the same for both atoms. The second concerns the connectivity of a pore in the periodic crystal. A path through the voids may close within one cage, or it may continue into neighboring unit cells as a channel.

The mathematics for both questions already exists. Localized persistent commutative algebra (LPCA), introduced by He, Suwayyid and Wei \cite{he2026lpca}, localizes the Stanley--Reisner theory of a simplicial complex at a single vertex. It proves that the information at that vertex splits into two parts, a deletion and a link, coupled by an attachment map, and it shows that this map holds information which the two parts, taken separately, do not determine. For periodic structures, homological percolation distinguishes the giant cycles, which wind around the periodic cell, from the cycles that close within it \cite{bobrowski2022percolation}, percolating lengths have been extracted from the topological persistence of porous media \cite{robins2016percolating}, and Zeo++ reports the dimensionality of the channel system open to a probe of a given size \cite{willems2012zeo}. LPCA was introduced as a mathematical theory, and channel dimensionality is commonly evaluated at one probe size as a geometric descriptor. What remains to be established is the passage from this mathematics to the atoms of a periodic crystal and to their chemistry: how the three objects are obtained for every atom of a framework over the relevant range of lengths, what the deletion, the link and the attachment of an atom mean for a node or a linker, and whether these objects, computed from the structure alone, hold the information that predicts adsorption and diffusion.

In this work, we establish this connection using only the core of a crystal structure: the atomic positions, the lattice and the element of each atom. LPCA is evaluated at every atom of the periodic crystal, and the atom is treated as a building block. Removing it leaves the deletion, the framework without that block, in which the remaining atoms form fragments, open rings and windows, and closed cages on their own. The interface between the block and its neighboring atoms is the link, which at bond distances corresponds to the coordination shell. The way the block is joined to the deletion along this interface is the attachment, measured by the rank and the kernel of the Mayer--Vietoris map from link to deletion: the rank counts the gaps that the atom fills, and the kernel counts the rings and cage walls that the atom completes. The attachment is the part of the description that goes beyond coordination: for two atoms with the same coordination environment, and hence the same link at bond distances, it states whether each bridges separate fragments, closes a ring or lies on the wall of a cage. Tracked from bond lengths to the dimensions of cage walls, and collected by the element groups as described in \cite{chen2025cstl}, which keep the metals of the nodes apart from the atoms of linkers and functional groups, the three objects assign to node and linker atoms a defined role in framing rings, cages and windows. A periodic winding rank complements them: over the whole range of void sizes, it gives the number of independent directions in which the pores connect into channels across unit cells.

We compare this interpretation with independent analyses of coordination and of pore geometry, apply it to MOFs, porous polymer networks and zeolites with one set of features and one fixed learning protocol, and use paired ablations, which remove one part of the features at a time, together with feature attribution to identify the structural parts that contain the predictive information for adsorption and for diffusion, in particular what the attachment adds to the link. Ablation and attribution establish predictive associations, and we relate them to physical mechanisms only where the structural comparisons or the established physics of adsorption and transport support the reading.

The remainder of this paper is organized as follows. Section \ref{sec:results} introduces the link, deletion, attachment and periodic winding descriptors, examines their chemical interpretation and its agreement with independent structural analyses, and presents the prediction, ablation and attribution results for gas adsorption and diffusion across different porous materials. Section \ref{sec:conclusion} summarizes the principal findings, while Section \ref{sec:methods} provides the mathematical foundations, computational procedures and model evaluation details.

\section{Results}\label{sec:results}

\subsection{Link, deletion and attachment of atoms in porous frameworks}\label{sec:res_flow}
\begin{figure}[!htp]
\centering
\includegraphics[width=6.7in]{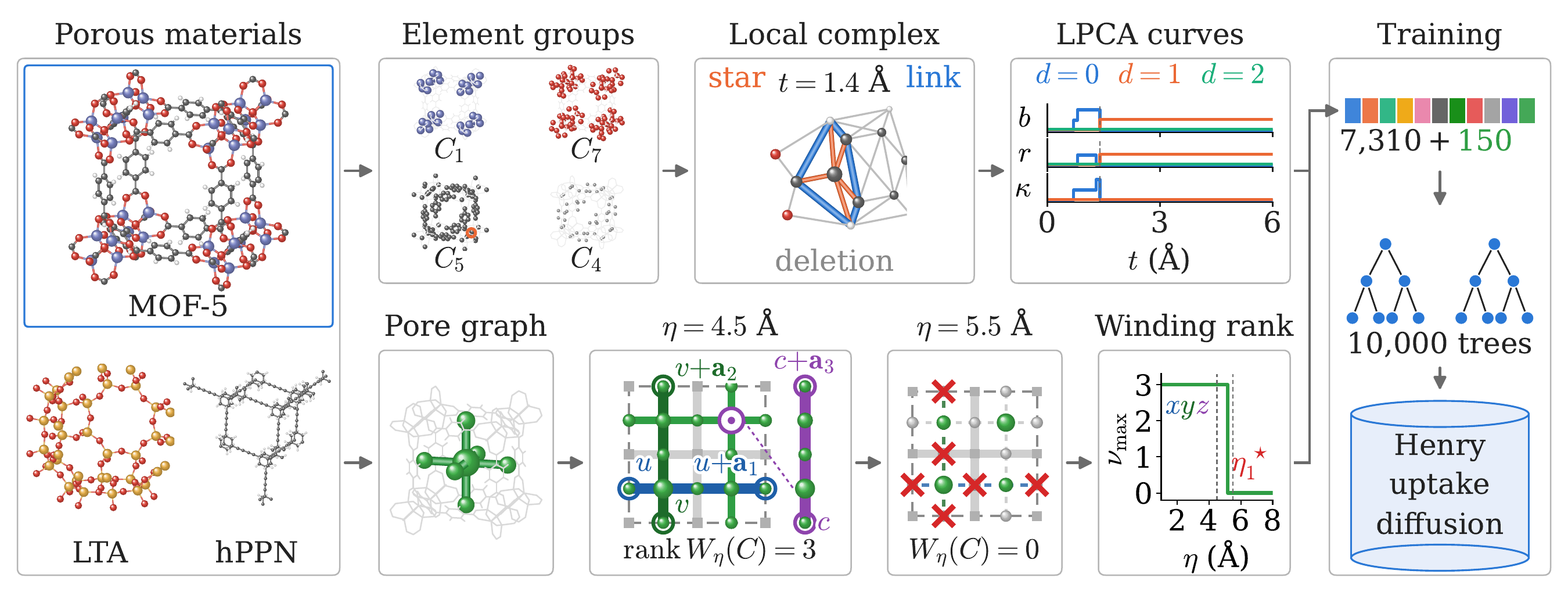}
\caption{From the core structure of a porous solid to the features. Porous materials: MOF-5 (CoRE MOF entry \texttt{EDUSIF}), the zeolite LTA and a hypothetical porous polymer network (hPPN), each given by atomic coordinates. Element groups: the Zn ($C_1$), O ($C_7$), C ($C_5$) and H ($C_4$) atoms of this MOF. Local complex: for a selected atom, the alpha complex at radius $t$ gives the star (orange), which is the block with the contacts it makes, the link (blue), which is the interface with the neighbors, and the deletion (gray), which is the framework without the block. LPCA curves: the link Betti numbers $b_d$, the attachment ranks $r_d$ and the attachment nullities $\kappa_d$ of this atom as functions of $t$. With the deletion Betti numbers $b^{D}_d$, summed over the atoms of each element group and completed by the onset and offset values of the attachment events, they form the local descriptor of 7,310 features. Pore graph: Delaunay tetrahedra joined by shared triangular faces. At $\eta=4.5$~\AA{}, the blue, green and purple paths join $u$ to $u+\mathbf a_1$, $v$ to $v+\mathbf a_2$ and $c$ to $c+\mathbf a_3$, three independent lattice translations, so that $\operatorname{rank}W_\eta(C)=3$. At $\eta=5.5$~\AA{}, the connections marked with crosses are excluded and the illustrated component has $\operatorname{rank}W_\eta(C)=0$. Winding rank: the maximum rank $\nu_{\max}(\eta)$ over the components of the pore graph, with $\eta_1^\star$ the onset of winding as $\eta$ decreases; the winding descriptor has 150 features. 
Training: The 7,310 local LPCA features and 150 periodic winding features are combined into a single descriptor of each structure. These descriptors are used to train separate gradient boosted decision tree models with 10{,}000 trees for predicting gas adsorption and diffusion properties. The pore graph panels are schematic illustrations of how periodic channel connections change as the threshold $\eta$ increases. The winding transition computed for the representative MOF is presented in Fig.~\ref{fig:lpca_analysis}e. LPCA, localized persistent commutative algebra; MOF, metal--organic framework.}
\label{fig:flow}
\end{figure}

The input consists of the information contained in any crystal structure: the atomic positions, the lattice and the elements (Fig.~\ref{fig:flow}). The features are constructed in successive steps, each of which addresses a chemical question: which atom, at which length, in which structural motif, of which chemical kind, and along which pathway in the pore space.

A porous solid is assembled from building units, the smallest of which is the atom. One atom $v$ is regarded as a building block and removed from the crystal. Three objects then locate $v$ in the structure (Fig.~\ref{fig:flow}). The deletion $D$ is the framework with the block removed, the structure that the remaining atoms form in the absence of $v$. The link $L$ is the interface between the block and its neighboring atoms. It consists of the atoms in contact with $v$ and the contacts among them, and it represents the coordination environment of $v$ and, at larger radii, the surrounding shell of atoms. The attachment describes how the block is joined to the deletion along this interface. LPCA decomposes the algebraic information at a single vertex into these two parts, the deletion and the link, and couples them by the attachment map \cite{he2026lpca}. Here this decomposition is evaluated at every atom of a periodic crystal and over a range of lengths, and the three objects are interpreted as statements about nodes, linkers, rings, windows and cages.

The length scale is introduced through atomic contact. Balls of one common radius $t$ grow from the atomic centers of the periodic crystal, and the alpha complex \cite{edelsbrunner1994alpha} registers which atoms are in contact at a given radius. Bonded atoms come into contact first, then the members of a coordination shell, then the atoms lining a ring or a window, and toward $t=6$~\AA{} the walls of the cages. The scale $t$ is thus a distance measured to atomic centers, with one radius for the atoms of any element: two atoms come into contact at half their separation, and a ring or a window fills at the radius of the largest sphere that can pass when the atoms are treated as points. These geometric lengths exceed the openings accessible to a gas molecule by about one atomic radius, because the accessible openings also depend on the sizes of the atoms (Section~\ref{sec:validation}).

For a given $t$, the three objects are summarized by counting motifs of three kinds, given by the homological degree $d$: connected fragments ($d=0$), loops ($d=1$) and closed shells ($d=2$). In the link, the Betti numbers $b_d(t)$ count the separate groups of neighbors, the loops of neighbors that encircle the atom and the shells of neighbors that enclose it. At bond distances, each bonded neighbor of a metal atom forms a group of its own, so the number of groups corresponds to the coordination number (Section~\ref{sec:validation}). In the deletion, taken within $12$~\AA{} of the atom, the Betti numbers $b^{D}_d(t)$ count the fragments of this neighborhood, the rings and windows that are still open, and the pockets and cages that are closed within it, all of which exist independently of the atom. Over the range of $t$ used here, the link taken in this neighborhood is the link in the full periodic crystal (Methods). The Betti numbers are reduced, so in degree zero they are one less than the number of groups or of fragments.

The attachment specifies the fate of each interface motif within the remaining structure. It is the map $\iota_d:\widetilde H_d(L)\to\widetilde H_d(D)$ of the Mayer--Vietoris sequence for the union of the block and the deletion (Methods). The rank $r_d(t)$ counts the interface motifs that survive in the deletion. Each is a gap that the atom fills on attachment: the space separating fragments that only this atom bridges, a loop of neighbors that the atom fills, or a shell of neighbors that encloses the atom. The nullity $\kappa_d(t)$, the dimension of the kernel, counts the interface motifs that the deletion already closes. With each of these the atom completes a ring, when the neighbors are also joined elsewhere, or the wall of a cage, when the remaining atoms cap the loop. Two atoms with identical coordination environments can therefore have different structural roles, a bridge or a member of a ring, the center of an open window or a site on a cage wall, and the attachment distinguishes them (worked examples in Methods).

The attachment holds information that the link and the deletion, taken separately, do not determine \cite{he2026lpca}. The Betti numbers of the link describe the interface, and those of the deletion describe the framework around it. Each bounds the rank of the attachment from above, and neither fixes it, because the rank depends on how the interface lies within the framework. The balance of the Mayer--Vietoris sequence states what the attachment means for the structure: the framework with the atom differs from the framework without it by the loss of one gap for each unit of rank and by the gain of one ring or one enclosed cavity for each unit of nullity (Methods).

Chemical identity is introduced through the element of the block. Atoms are assigned to the element groups introduced in \cite{chen2025cstl}, which reflect chemical roles as described in Section \ref{sec:methods}: main group metals ($C_0$) and transition and inner transition metals ($C_1$) for the metal nodes; carbon ($C_5$) and hydrogen ($C_4$) for the backbone of the linkers; chalcogens ($C_7$) and nitrogen and phosphorus ($C_6$) for the atoms that coordinate the metals and for heteroatoms; halogens ($C_3$) for functional groups; and metalloids ($C_2$), which include the silicon of zeolites. A ninth group ($C_8$) holds any element outside these categories, and a further group, $C_{\mathrm{all}}$, contains all atoms. The curves of the atoms in a group are summed and divided by the volume of the unit cell. A feature is thus the density, in the crystal, of atoms of one chemical kind that have one structural role at one length scale, for example the carbon atoms that complete a cage wall at $4$~\AA{}. A local complex contains the neighboring atoms of any element, so a node is described together with the linkers bound to it, and a linker together with the nodes it joins. The curves are supplemented by the values of $t$ at which the atoms of each group first and last fill a gap or complete a motif.

A second descriptor complements the local one, because the connection of pores across unit cells is a property of the entire periodic crystal and lies outside the neighborhood of any single atom. The Delaunay tetrahedra of the atomic positions are the pockets enclosed by four neighboring atoms, and two pockets are connected through the triangular window that they share. Keeping the pockets that hold a sphere of radius $\eta$ and the windows through which such a sphere can move from one pocket to the next, measured to the atomic centers, gives a periodic pore graph (Fig.~\ref{fig:flow}). A closed path in this graph either returns to the starting pocket, as inside a cage, or arrives at a periodic copy of that pocket in another unit cell, as along a channel. The winding rank counts the independent lattice directions in which such channel paths exist, from zero for isolated cages to three for a pore network that crosses the crystal in three dimensions. The dimensionality of a channel system at one probe size is a standard output of Zeo++ \cite{willems2012zeo}, cycles that wind around a periodic cell are the giant cycles of homological percolation \cite{bobrowski2022percolation}, and percolating lengths have been read from topological persistence \cite{robins2016percolating}; here the winding rank is followed over the whole range of void sizes. The local and winding descriptors are concatenated, and gradient boosted decision trees with fixed hyperparameters are trained separately for each property as described in Section \ref{sec:methods}.

\subsection{Composition of the four sets of porous materials}
\label{sec:workflow_overview}
\begin{figure}[!htp]
\centering
\includegraphics[width=6.7in]{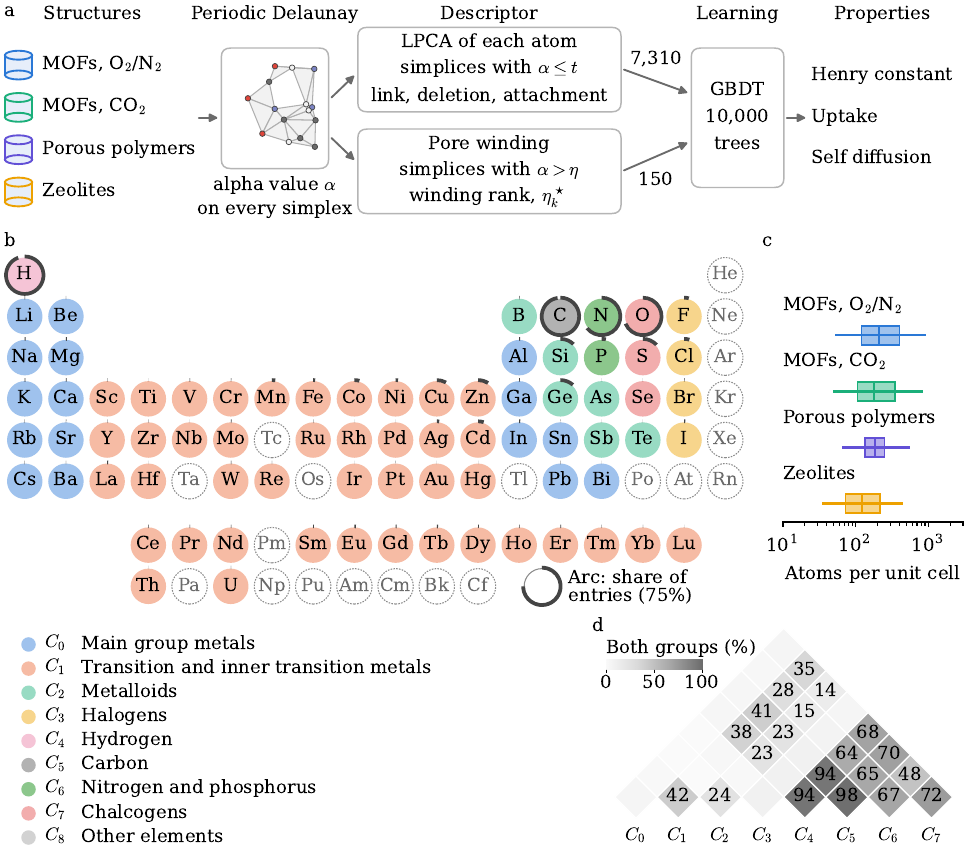}
\caption{Workflow and composition of the four sets of porous materials. (a) The simplices of the periodic Delaunay triangulation are assigned an alpha value $\alpha$. The local descriptor of localized persistent commutative algebra (LPCA) collects the link, the deletion and the attachment of each atom on the simplices with $\alpha\leq t$ within $12$~\AA{}, and the winding descriptor is computed on the pore graph of the simplices with $\alpha>\eta$; both enter gradient boosted decision trees (GBDT) that predict the properties. (b) Elements colored by element group, with the names of the groups below. The dark arc on an element shows the fraction of the 33,182 entries that contain it, and dashed circles mark elements absent from the four sets. (c) Atoms per unit cell in the four sets: median, interquartile range and range from the 5th to the 95th percentile. (d) Percentage of entries that contain both groups of a pair; the cells next to the group labels give the occurrence of each single group. Groups $C_0$ to $C_7$ are shown. MOF, metal--organic framework.}
\label{fig:overview}
\end{figure}

The method is applied to four sets of porous materials: MOFs with O$_2$ and N$_2$ adsorption and self diffusion data from molecular simulation \cite{orhan2022}, MOFs with CO$_2$ Henry constants \cite{park2023}, hypothetical porous polymer networks with CH$_4$ uptake data \cite{martin2014} and zeolites with H$_2$ adsorption data \cite{sun2021}. Figure~\ref{fig:overview} places the two descriptors of Fig.~\ref{fig:flow} in the full workflow, from the periodic Delaunay triangulation to the predicted property (Fig.~\ref{fig:overview}a), and summarizes the chemistry and the size of the structures (Fig.~\ref{fig:overview}b--d).

The four sets differ in composition (Fig.~\ref{fig:overview}b--d). They contain 33,182 entries and 28,155 distinct structures, because part of the CoRE MOFs occurs in both MOF sets, and 75 chemical elements are represented, all of which fall within the groups $C_0$ to $C_7$. Carbon and hydrogen, the atoms of the organic backbone, are present in nearly all entries, followed by oxygen and nitrogen. Transition and inner transition metals ($C_1$) occur only in the two MOF sets, whereas the porous polymer networks contain eleven elements and the zeolites only silicon and oxygen. The unit cells hold from ten to several thousand atoms (Fig.~\ref{fig:overview}c), and the joint occurrence of element groups shows which chemical kinds meet in one structure (Fig.~\ref{fig:overview}d). This diversity motivates the collection of the local descriptor by element group, which keeps metal nodes, linker atoms and heteroatoms apart, while the group $C_{\mathrm{all}}$ of all atoms captures the geometry irrespective of chemistry.

\subsection{Chemical interpretation of link, deletion, attachment and periodic winding}
\label{sec:mof5_topology}
The construction assigns each unit of framework chemistry to a definite part of the description. The coordination environment of a metal corresponds to the link of the metal atom at bond distances, in which each bonded neighbor is a separate component. The atoms of a linker are collected in the element groups of the backbone and of the coordinating atoms, and at larger radii the link of an atom shows whether it lines a pore: the shell of neighbors closes once the voids that border the atom have filled, so a shell that remains open marks an atom on the wall of a wide pore, and a shell that closes at a short radius marks an atom enclosed by its neighbors. Rings, such as the aromatic rings of a linker, appear in two places: as loops of the deletion, which exist without the atom, and as attachment nullity in degree zero, with one unit for each ring that the atom closes. Windows are loops as well, and they stay open to larger radii, until the growing balls fill them. Cavities appear in degree two: a closed shell of the deletion is a pocket or a cage of the surrounding framework, a unit of attachment nullity in degree one places the atom on the wall of a cage, and a unit of attachment rank in degree two is a cavity of the deletion that the atom itself occupies. The connection of cages through windows into channels across unit cells is given by the winding rank.

\begin{figure}[!htp]
\centering
\includegraphics[width=6.7in]{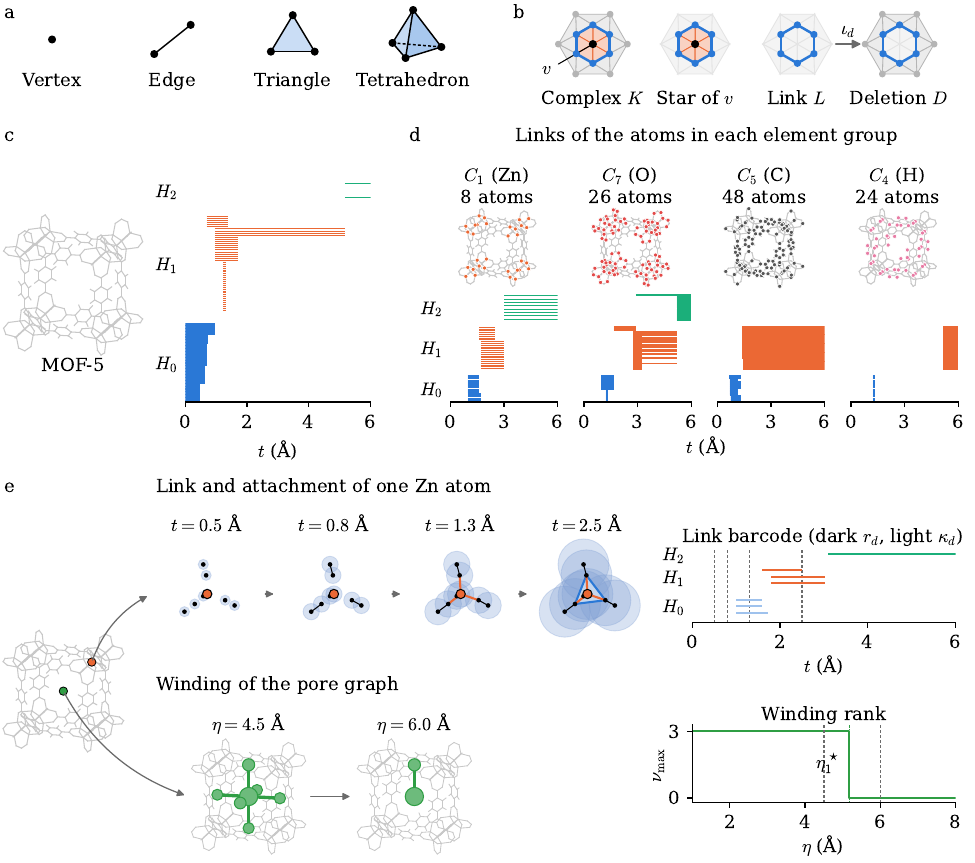}
\caption{Link, deletion, attachment and winding illustrated with MOF-5. (a) Vertex, edge, triangle and tetrahedron, the simplices of the alpha complex. (b) A simplicial complex $K$ with the star, the link $L$ and the deletion $D$ of a vertex $v$, which satisfy $K=D\cup\mathrm{st}(v)$ and $D\cap\mathrm{st}(v)=L$. The attachment map $\iota_d$ is induced by the inclusion of $L$ in $D$. (c) The structure and the persistent homology of the bulk crystal in degrees zero, one and two, given per primitive cell for $t\leq6$~\AA{}. Four long $H_1$ intervals end at $5.17$~\AA{}, where two $H_2$ intervals begin. The number of intervals with a given birth and death in a block of $m\times m\times m$ primitive cells is a cubic polynomial in $m$, and its leading coefficient, obtained from the blocks with $m=2$ to $5$, is the number per cell. Intervals shorter than $0.1$~\AA{} are omitted. (d) Persistence of the links, grouped by the element group of the central atom: $C_1$ (Zn, 8 atoms), $C_7$ (O, 26 atoms), $C_5$ (C, 48 atoms) and $C_4$ (H, 24 atoms). Each link is taken in the complex of all atoms. (e) One Zn atom and the pore space. For the Zn atom, the surrounding alpha complex is drawn at four values of $t$ beside the link barcode, in which dark and light intervals mark the parts counted by the attachment rank $r_d$ and by the attachment nullity $\kappa_d$. For the pore space, the periodic pore graph is drawn at $\eta=4.5$ and $6.0$~\AA{} beside the maximum winding rank $\nu_{\max}(\eta)$, which changes at $\eta_1^\star=5.17$~\AA{}. Lengths are measured to atomic centers. LPCA, localized persistent commutative algebra.}
\label{fig:lpca_analysis}
\end{figure}

MOF-5 illustrates the construction and these readings (Fig.~\ref{fig:lpca_analysis}). Its Zn$_4$O nodes are joined by linkers that consist of two carboxylate groups and a benzene ring. Figure~\ref{fig:lpca_analysis}a,b shows the simplices of the alpha complex and the star, link and deletion of one vertex. In the persistence barcode of the bulk crystal (Fig.~\ref{fig:lpca_analysis}c), the chemistry can be followed in order of length: intervals in $H_0$ end where bonded atoms come into contact, short $H_1$ intervals mark the rings, and long $H_1$ intervals end where the windows that join the cages fill, at which radius the two cages of the primitive cell are enclosed and $H_2$ intervals begin. The barcode counts these motifs for the crystal as a whole; the local objects give the role of each atom in forming them.

The links, resolved by element, distinguish the building units (Fig.~\ref{fig:lpca_analysis}d). For the Zn atoms of the nodes ($C_1$), loops of neighbors form and then close into a shell that encloses the metal. The oxygen atoms ($C_7$), which bind the metal, also develop loops and then closed shells as $t$ grows: near $3$~\AA{} for the central oxygen atom of a node, and only where the windows fill for the carboxylate oxygen atoms, which line the pore. For the carbon atoms ($C_5$), loops associated with the aromatic backbone persist over the whole range, and for the hydrogen atoms ($C_4$) loops appear only where the large openings fill. The shells of the carbon and hydrogen atoms stay open throughout: the backbone of the linker lines the pore wall, whereas the metal is enclosed by its neighbors. Summation by element group transfers these distinct roles to the features.

One Zn atom shows the three objects together (Fig.~\ref{fig:lpca_analysis}e). Below bond distances, the atom is isolated and its link is empty. At $t=1.3$~\AA{}, it is in contact with four oxygen atoms, and the link consists of four separate points, the coordination shell of the metal. The deletion is the framework without this atom, and in it the four oxygen atoms remain joined through the other Zn atoms of the node and the carboxylate groups. The attachment therefore has nullity $\kappa_0=3$ and rank $r_0=0$: the metal closes three independent rings when it joins the framework. At larger $t$, loops form in the link and survive in the deletion, and near $3$~\AA{} the neighbors close into a shell with $r_2=1$, which bounds a cavity of the deletion that the metal fills.

The winding rank describes the pore space of the same crystal (Fig.~\ref{fig:lpca_analysis}e). At $\eta=4.5$~\AA{}, the pore graph connects periodic copies in three independent lattice directions, so the pores form channels that cross the crystal in three dimensions. As the threshold increases, these connections are lost, and the winding rank falls to zero at $\eta_1^\star=5.17$~\AA{}, the radius at which the long $H_1$ intervals of the bulk barcode end and the $H_2$ intervals begin. At this length the windows that join neighboring cages close: the cages become enclosed and the channels are interrupted.

In this example, the link of the metal gives its coordination, the deletion gives the framework around it, and the attachment gives the part that the metal takes in that framework: the closure of three rings at bond distances and the filling of a cavity near $3$~\AA{}. Coordination and pore dimensions are also the subject of conventional analyses, with which the next section compares the link and the winding across many structures. Neither analysis reports the role recorded by the attachment; its meaning follows from the Mayer--Vietoris sequence, and its relevance to adsorption and diffusion is assessed through its predictive contribution (Section~\ref{sec:ablation}).

\subsection{Agreement with coordination chemistry and pore geometry}
\label{sec:validation}
\begin{figure}[!htp]
\centering
\includegraphics[width=6.7in]{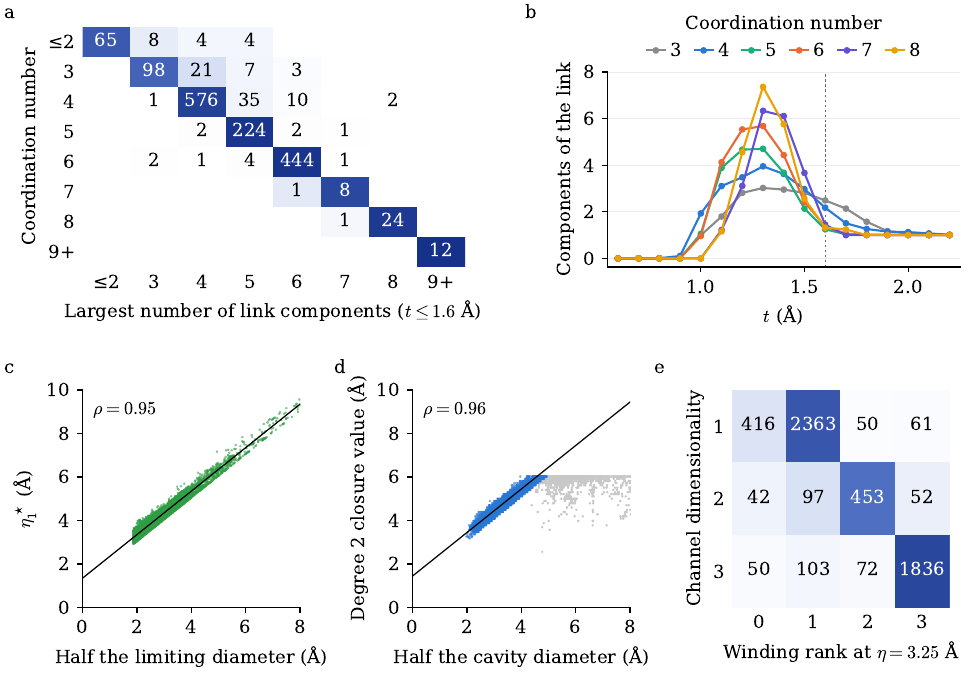}
\caption{Agreement with coordination chemistry and pore geometry. (a) Coordination number of the 1,561 metal sites in 1,000 CoRE MOFs at which CrystalNN and a bond length cutoff return identical atoms, against the largest number of connected components of the link over the bond range $t\le1.6$~\AA{}, an evaluation that takes no input from the reference. Cells give numbers of sites, of which 93.0\% lie on the diagonal. Evaluated instead at the bond scale of the reference shell, the first grid value at which the longest bond has formed, the number of link components equals the coordination number at 99.0\% of these sites. (b) Mean number of link components against $t$ for the sites of each coordination number, with an empty link counted as zero; the dashed line marks $t=1.6$~\AA{}. (c) Winding threshold $\eta_1^\star$ against half the pore limiting diameter of Zeo++ for the 5,595 MOFs of the O$_2$ and N$_2$ set. The line has unit slope and the median offset, and $\rho$ is the Spearman correlation. (d) Closure value of degree two, the largest value of $t$ at which the link of an atom closes into a shell, against half the largest cavity diameter of Zeo++. Blue, the 4,195 structures in which every atom is enclosed within $6$~\AA{}, with their correlation $\rho$; gray, structures with larger cavities, for which the closure saturates. (e) Channel dimensionality of Zeo++ for a probe of radius $1.86$~\AA{} against the maximum winding rank at $\eta=3.25$~\AA{}. This threshold follows from the median offset of (c) alone: it is the value on the grid of $\eta$ nearest to the probe radius plus this offset. Cells give numbers of structures. Lengths of the present method are measured to atomic centers. MOF, metal--organic framework.}
\label{fig:validation}
\end{figure}

A link in an alpha complex is defined by geometry, and interpreting it as a coordination shell requires independent validation. We drew 1,000 CoRE MOFs at random and determined the coordination shells of the distinct metal sites by two methods that make no use of the alpha complex: CrystalNN \cite{pan2021} and a bond length cutoff from covalent radii \cite{cordero2008} (Supporting Information, Section~S5). The two methods return identical atoms at 1,561 of the 2,458 sites, and these sites serve as the reference. The link is first evaluated with no input from this reference. As $t$ grows, the neighbors of a metal atom come into contact with it as separate components of the link, and they merge once contacts form among them (Fig.~\ref{fig:validation}b). The largest number of link components over the bond range $t\le1.6$~\AA{}, a limit fixed before the comparison (Supporting Information, Section~S5), equals the coordination number at 93.0\% of the 1,561 sites and lies within one of it at 97.8\% (Fig.~\ref{fig:validation}a). Where the two differ, the count mostly exceeds the coordination number, because atoms outside the bonded shell come into contact with the metal before the bonded neighbors merge. The agreement changes by a few percent with the range of $t$ (Supporting Information, Section~S5), and it is 83.2\% against CrystalNN alone on the full set of sites, which includes those where the two reference methods disagree. A second evaluation takes the value of $t$ from the reference. At the first grid value at which the longest bond of the reference shell has formed, the number of link components equals the coordination number at 99.0\% of the 1,561 sites, and at 92.7\% of the full set against CrystalNN. The first result quantifies the recovery of the coordination number from the link alone; the second supports the reading of the link of a metal atom, at bond distances, as its coordination shell.

Pore geometry requires a similar comparison. The lengths used here are measured to atomic centers with one radius for the atoms of any element, whereas an opening accessible to a probe molecule, as computed by Zeo++ \cite{willems2012zeo}, also depends on the radii of the lining atoms. For the 5,595 MOFs of the O$_2$ and N$_2$ set, the winding threshold $\eta_1^\star$ follows the pore limiting diameter of Zeo++ (Spearman $\rho=0.95$; Fig.~\ref{fig:validation}c) and exceeds half of it by a median of $1.35$~\AA{}, about one atomic radius. The difference is $1.52$~\AA{} in the zeolites and $1.14$~\AA{} in the porous polymer networks, close to the van der Waals radii of oxygen and of hydrogen, the outermost atoms of these two kinds of solid. Cavities are registered in degree two through the atoms that line them. In the 4,195 MOFs in which every atom is enclosed within the range of $t$, the largest $t$ at which the link of an atom closes into a shell is the radius of the largest empty sphere among atomic centers, rounded up to the grid of $t$ (Supporting Information, Section~S5). This relation is internal to the method. Against the independent analysis by Zeo++, the closure value follows the largest cavity diameter ($\rho=0.96$; Fig.~\ref{fig:validation}d) and exceeds half of it by a median of $1.44$~\AA{}.

For the channels, the comparison requires one calibrated length, because Zeo++ assigns the channel dimensionality for a probe of radius $1.86$~\AA{} measured to the surfaces of the atoms. The threshold of the winding rank is set to this radius plus the median offset of $\eta_1^\star$ from half the pore limiting diameter on the structures compared, which gives $\eta=3.25$~\AA{} on the grid. The threshold thus follows from the offset alone and is fixed before the two descriptors are compared (Supporting Information, Section~S5). At this threshold, the winding rank equals the channel dimensionality in 83\% of the MOFs (Fig.~\ref{fig:validation}e). The agreement is 89.1\% and 66.0\% one grid step of $0.25$~\AA{} below and above. The remaining disagreements may partly reflect atomic radii, which differ from element to element and which distances to atomic centers leave out. The lengths of the method are therefore geometric counterparts of the pore limiting and cavity diameters, shifted by about one atomic radius, and they are interpreted in this sense below.

These comparisons establish the chemical relevance of the descriptors on structural grounds, before any property enters. The link of a metal atom at bond distances corresponds to its coordination shell, the radius at which the last shell of neighbors closes corresponds to the largest cavity, and the threshold and the rank of the winding correspond to the limiting window and to the dimensionality of the channels. For the channels, the agreement extends to the other three sets: at the threshold given by the offset of each set, the winding rank equals the channel dimensionality in $85$ to $99\%$ of the structures (Supporting Information, Section~S5). The description thus yields, from a single construction, the alpha values of the periodic Delaunay triangulation, counterparts of the quantities that coordination analysis and pore analysis report separately, and through the attachment it adds what neither reports: the way each atom is built into the rings and cage walls of the framework.

\subsection{Prediction of adsorption and diffusion}\label{sec:res_accuracy}
Prediction tests whether the description holds the information that relates a structure to the two properties, and the use of identical features and model settings for every target tests how generally it applies. We trained separate models for thirteen targets: eight O$_2$ and N$_2$ adsorption and self diffusion targets of the CoRE MOF 2019 structures, and five adsorption targets of MOFs, porous polymer networks and zeolites. Table~\ref{tab:results} lists the results beside reported values of published models, with the error metrics for which a reference value is available. For O$_2$ and N$_2$, the reference values come from descriptor models \cite{orhan2022}, MOFTransformer \cite{kang2023transformer} and PMTransformer \cite{park2023}. For the eight targets, the mean test $R^2$ of the present model lies between $0.83$ and $0.91$, against $0.70$ to $0.83$ for the best values reported for these reference models, and its errors are lower on every metric listed in Table~\ref{tab:results}. The reference models draw on richer inputs: the two transformers add force field energy grids to the atom graph and are pretrained on large libraries of hypothetical structures \cite{kang2023transformer,park2023}, and the descriptor models combine geometric pore descriptors with chemical features \cite{orhan2022}, whereas the present input consists of the atomic positions, the lattice and the elements. The reference studies used their own selections of structures and test partitions, so the comparison is one of reported values, each obtained under its own protocol.
\begin{table*}[!htp]
\centering
\begin{threeparttable}
\caption{Prediction accuracy of the LPCA and winding features beside reported values of published models. Values for this work are means over ten partitions and ten model seeds, followed by the standard deviation of the ten partition means. For the O$_2$ and N$_2$ targets, the last column gives, for each metric, the best score reported for the descriptor models, MOFTransformer and PMTransformer, and names that model; for the additional sets, it gives the CGCNN score reported with the data. All reported scores were obtained on the partitions of the reference studies; $N$ is the number of structures evaluated in this work.}
\label{tab:results}
\footnotesize
\setlength{\tabcolsep}{5pt}
\renewcommand{\arraystretch}{1.07}
\begin{tabular*}{\textwidth}{@{\extracolsep{\fill}}l r l r l@{}}
\toprule
Property & $N$ & Metric & LPCA + winding & Reported value \\
\midrule
\multicolumn{5}{@{}l}{\textit{CoRE MOF 2019: adsorption}} \\
\addlinespace[2pt]
\multirow{2}{*}{N$_2$ Henry constant} & \multirow{2}{*}{4,744} & $R^2$ & $0.849\pm0.016$ & Descriptor model: $0.70$ \\
 & & RMSE ($10^{-7}$) & $6.35\pm0.31$ & Descriptor model: $8.94$ \\
\addlinespace[2pt]
\multirow{2}{*}{O$_2$ Henry constant} & \multirow{2}{*}{5,036} & $R^2$ & $0.895\pm0.014$ & Descriptor model: $0.74$ \\
 & & RMSE ($10^{-7}$) & $6.07\pm0.33$ & Descriptor model: $9.60$ \\
\addlinespace[2pt]
\multirow{3}{*}{N$_2$ uptake} & \multirow{3}{*}{5,132} & $R^2$ & $0.865\pm0.018$ & MOFTransformer: $0.78$ \\
 & & MAE ($10^{-2}$) & $3.93\pm0.22$ & PMTransformer: $6.90$ \\
 & & RMSE ($10^{-2}$) & $5.93\pm0.43$ & Descriptor model: $8.62$ \\
\addlinespace[2pt]
\multirow{3}{*}{O$_2$ uptake} & \multirow{3}{*}{5,241} & $R^2$ & $0.907\pm0.009$ & MOFTransformer: $0.83$ \\
 & & MAE ($10^{-2}$) & $3.52\pm0.16$ & MOFTransformer: $5.10$ \\
 & & RMSE ($10^{-2}$) & $5.47\pm0.20$ & Descriptor model: $9.28$ \\
\midrule
\multicolumn{5}{@{}l}{\textit{CoRE MOF 2019: self diffusion}} \\
\addlinespace[2pt]
\multirow{3}{*}{N$_2$, 1 bar} & \multirow{3}{*}{5,056} & $R^2$ & $0.834\pm0.018$ & MOFTransformer: $0.77$ \\
 & & MAE ($10^{-5}$) & $3.05\pm0.10$ & MOFTransformer: $4.52$ \\
 & & RMSE ($10^{-5}$) & $4.15\pm0.12$ & Descriptor model: $5.00$ \\
\addlinespace[2pt]
\multirow{2}{*}{N$_2$, infinite dilution} & \multirow{2}{*}{5,192} & $R^2$ & $0.836\pm0.016$ & Descriptor model: $0.76$ \\
 & & RMSE ($10^{-5}$) & $4.61\pm0.23$ & Descriptor model: $5.50$ \\
\addlinespace[2pt]
\multirow{3}{*}{O$_2$, 1 bar} & \multirow{3}{*}{5,223} & $R^2$ & $0.852\pm0.011$ & MOFTransformer$^{a}$: $0.78$ \\
 & & MAE ($10^{-5}$) & $2.92\pm0.10$ & PMTransformer: $3.99$ \\
 & & RMSE ($10^{-5}$) & $4.11\pm0.17$ & Descriptor model: $4.98$ \\
\addlinespace[2pt]
\multirow{2}{*}{O$_2$, infinite dilution} & \multirow{2}{*}{5,097} & $R^2$ & $0.827\pm0.011$ & Descriptor model: $0.74$ \\
 & & RMSE ($10^{-5}$) & $4.06\pm0.15$ & Descriptor model: $4.95$ \\
\midrule
\multicolumn{5}{@{}l}{\textit{Additional porous materials: adsorption}} \\
\addlinespace[2pt]
MOF, CO$_2$ $\log K_{\mathrm H}$ & 9,525 & MAE & $0.379\pm0.013$ & CGCNN: $0.494$ \\
Porous polymer, CH$_4$ at 1 bar & 17,846 & MAE & $0.354\pm0.043$ & CGCNN: $1.23$ \\
Porous polymer, CH$_4$ at 65 bar & 17,846 & MAE & $2.227\pm0.095$ & CGCNN: $7.70$ \\
Zeolite, H$_2$ Henry constant$^{b}$ & 216 & MAE & $0.152\pm0.031$ & CGCNN: $0.287$ \\
Zeolite, H$_2$ uptake at 77 K and 403 bar$^{b}$ & 216 & MAE & $2.127\pm0.287$ & CGCNN: $4.75$ \\
\bottomrule
\end{tabular*}
\begin{tablenotes}[flushleft]\footnotesize
\item \textit{Metrics and units.} Larger $R^2$ and smaller errors indicate better predictions. RMSE, root mean square error; MAE, mean absolute error. Henry constant RMSE is given in $10^{-7}$ mol kg$^{-1}$ Pa$^{-1}$, uptake errors in $10^{-2}$ mol kg$^{-1}$, and self diffusion errors in $10^{-5}$ cm$^2$ s$^{-1}$. The MAEs of the additional sets are in the units of their labels: $\log K_{\mathrm H}$ for CO$_2$, cm$^3$(STP) cm$^{-3}$ for CH$_4$ uptake, (g L$^{-1}$) bar$^{-1}$ for zeolite H$_2$ Henry constants, and g L$^{-1}$ for zeolite H$_2$ uptake.
\item \textit{Sources.} Descriptor models: \cite{orhan2022}; MOFTransformer: $R^2$ from \cite{kang2023transformer} and MAE from \cite{park2023}; PMTransformer: \cite{park2023}. CGCNN is the crystal graph convolutional neural network of \cite{xie2018cgcnn}; the listed CGCNN scores are the baseline values reported in \cite{chen2026itt}, whose own model is compared in the text. The data are from \cite{chung2019core,orhan2022,park2023,martin2014,sun2021}.
\item[$^{a}$] The descriptor model reports the same value.
\item[$^{b}$] Labels at 77 K from the Monte Carlo isotherms of \cite{sun2021}, as distributed with ITT \cite{chen2026itt}: the Henry constant is the slope of the isotherm over its three lowest pressures, $1.0$ to $7.4$ bar, and the uptake is the total loading at $403.4$ bar. Each partition of the 216 structures holds 172 training and 22 test structures.
\end{tablenotes}
\end{threeparttable}
\end{table*}

Identical features and model settings were applied to CO$_2$ adsorption in MOFs, CH$_4$ uptake in porous polymer networks and H$_2$ adsorption in zeolites (Table~\ref{tab:results}). For these five targets, the errors are lower than the values reported for a crystal graph network on these datasets \cite{xie2018cgcnn,chen2026itt}. The study that reports these values also introduces the pretrained ITT \cite{chen2026itt}. Its MAE is lower than that of the present model for the CO$_2$ Henry constants ($0.320$ against $0.379$) and higher for CH$_4$ uptake at 1 and 65 bar ($0.455$ and $3.09$) and for the zeolite Henry constant ($0.218$); for the zeolite uptake, the two models agree within the spread of the partitions ($2.19$, or $2.13$ without pretraining, against $2.127$). These published results likewise rest on their own test partitions, so the comparisons place the present results in context. One description, computed from the atomic positions, the lattice and the elements and used with one set of model settings, thus predicts thirteen targets for five gases in three classes of porous solids. Which parts of the description hold the predictive information is determined by the paired analyses of the next section, which compare variants of the feature set on shared partitions.

\subsection{Contribution of each part of the description}
\label{sec:ablation}
\begin{figure}[!htp]
\centering
\includegraphics[width=6.7in]{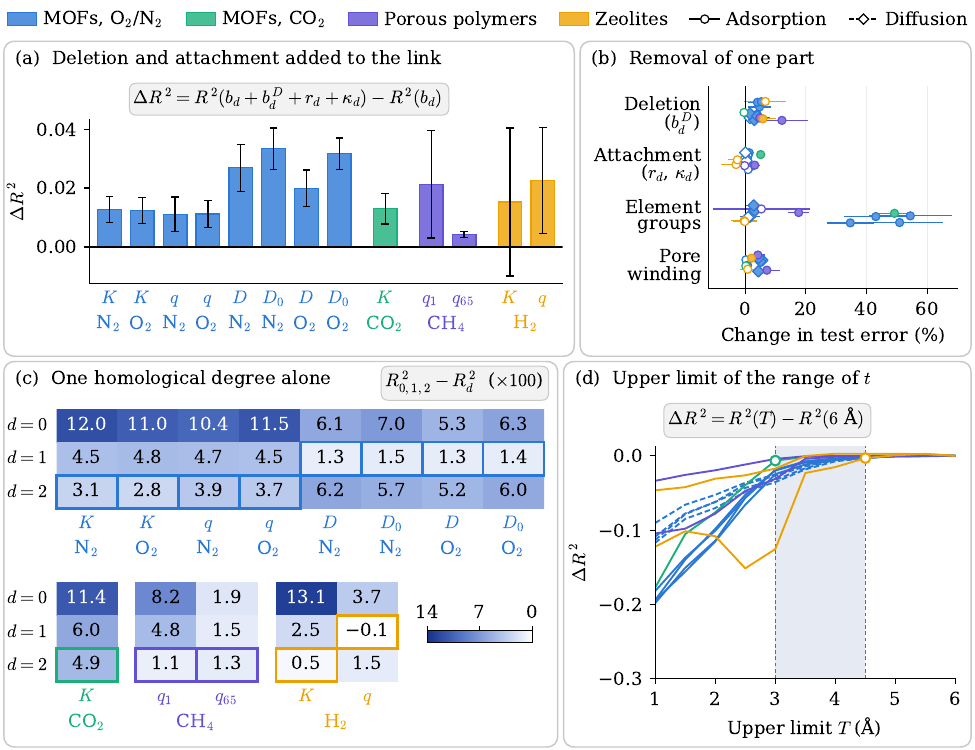}
\caption{Predictive contribution of each part of the feature set, from paired ablations. The variants share hyperparameters, ten partitions and ten model seeds. Values are means over the partitions, and error bars are the standard deviations of the partition means. Colors mark the four sets of materials; circles and solid lines mark adsorption, diamonds and dashed lines mark diffusion. (a) Difference in test $R^2$ between the complete local descriptor, in which the link Betti numbers $b_d$ are joined by the deletion Betti numbers $b^{D}_d$ and by the attachment ranks $r_d$ and nullities $\kappa_d$ with their event statistics, and the link Betti numbers alone, with winding excluded from both models. The gain is that of the deletion and the attachment together; their separate contributions are given in (b) and in Table~\ref{tab:ablation}. (b) Relative change in test mean squared error after removal of the deletion Betti curves, the attachment features, the nine element groups or the periodic winding. The group of all atoms is kept when the element groups are removed. Open markers indicate changes within one standard deviation. (c) Loss in test $R^2$, multiplied by 100, when the local descriptor is restricted to one homological degree: fragments and their closure into rings ($d=0$), loops ($d=1$) or closed shells ($d=2$). The reference is the local descriptor with the three degrees, and winding is excluded from both models. The eight O$_2$ and N$_2$ targets are on the first line and the five targets of the other sets on the second; outlined cells mark the best single degree for each target. (d) Change in test $R^2$ relative to the full range as the upper limit $T$ of the curves grows. The shaded band marks the values of $T$ beyond which each target stays within $0.01$ of the value at $T=6$~\AA{}. $K$, Henry constant; $q$, uptake ($q_1$ and $q_{65}$, at 1 and 65 bar); $D$ and $D_0$, self diffusion coefficient at 1 bar and at infinite dilution; MOF, metal--organic framework.}
\label{fig:ablation}
\end{figure}

Because each feature refers to a chemical part of a structure, the trained models can be used to determine which parts contain the predictive information. One part of the features is removed, the model is retrained with unchanged settings, partitions and model seeds, and the change in test error is recorded (Methods). These paired ablations measure the predictive information that a part adds to the others, and the statements below are to be understood in this sense. Information that the remaining parts also contain leaves the error unchanged, so a small change can reflect overlap between parts as well as the absence of information. Figure~\ref{fig:ablation} shows the gain from adding the deletion and the attachment to the link (a), the effect of removing one part (b), of keeping a single homological degree (c) and of limiting the range of $t$ (d), and Table~\ref{tab:ablation} lists the removals for the thirteen targets.

Together, the deletion and the attachment add information to the link. The link alone counts the fragments, loops and shells that the neighbors of an atom form; the deletion and the attachment add the surrounding structure and the part that the atom plays in it. Adding both to the link Betti numbers raises the mean test $R^2$ of the thirteen targets (Fig.~\ref{fig:ablation}a), by about $0.01$ for the O$_2$ and N$_2$ Henry constants and uptakes and by $0.02$ to $0.03$ for the diffusion coefficients, in each of the ten partitions for these eight targets. This gain belongs to the two objects jointly, and their separate contributions follow from further comparisons. Without the deletion Betti curves, the error of the complete feature set grows for twelve of the thirteen targets, most for CH$_4$ uptake at 1 bar and for the zeolites (Table~\ref{tab:ablation}). The exception is the CO$_2$ Henry constant, for which the joint gain comes almost entirely from the attachment.

Two comparisons show what the attachment adds to the link. The first adds the attachment features to the link Betti numbers alone. The variant without the deletion Betti curves and the winding consists of the link Betti curves and the attachment features, and it is compared with the link Betti curves alone, the reference of Fig.~\ref{fig:ablation}a (Supporting Information, Section~S6). With the attachment, the test $R^2$ is higher in each of the ten partitions for ten of the thirteen targets: by $0.004$ to $0.006$ for the O$_2$ and N$_2$ Henry constants and uptakes, by $0.009$ to $0.015$ for the four diffusion coefficients and the CO$_2$ Henry constants, and by a smaller amount for CH$_4$ uptake at 65 bar. These gains amount to between one third and one half of the joint gain of Fig.~\ref{fig:ablation}a for the O$_2$ and N$_2$ targets and to nearly all of it for CO$_2$. For CH$_4$ uptake at 1 bar and for the zeolite uptake, the $R^2$ is higher in eight of the ten partitions ($P=0.049$), and for the zeolite Henry constant the attachment gives no gain.

The second comparison removes the attachment from the complete feature set, in which the deletion Betti numbers and the winding remain (Table~\ref{tab:ablation}). The error then grows by $5\%$ for the CO$_2$ Henry constants and by $3\%$ for CH$_4$ uptake at 65 bar, in each of the ten partitions, and by about $1$ to $2\%$ for the O$_2$ and N$_2$ Henry constants and the N$_2$ uptake. The changes for O$_2$ uptake, for CH$_4$ uptake at 1 bar and for the four diffusion targets lie within the spread of the partitions: for these targets, the remaining features already hold what the attachment would add. For the two zeolite targets, the error is lower without the attachment, significantly so for the uptake; in this small set of a single composition, the attachment adds no predictive information to the link and the deletion.

Together, the two comparisons show that the attachment carries predictive information that the link lacks, for adsorption as well as for diffusion. For diffusion, this information is also available from the deletion Betti numbers and the winding: once the framework around each atom and the channels are described, the removal of the attachment leaves the error unchanged within the spread of the partitions. Such an overlap is consistent with the Mayer--Vietoris sequence, in which the Betti number of the deletion is the sum of the attachment rank and a second term (Methods), so that the curves of the deletion contain the rank as one of their parts. For most adsorption targets of the MOFs and the porous polymer networks, part of the information remains specific to the attachment, and the largest part for the CO$_2$ Henry constants, the one target to which the deletion Betti curves add nothing. The contribution of the attachment therefore depends on the property and on the class of material. The comparisons measure it as predictive information, and the physical origin of its larger weight for CO$_2$ remains to be examined by simulation.

Resolving the three objects by element is the largest single contribution to adsorption in the MOFs (Fig.~\ref{fig:ablation}b, Table~\ref{tab:ablation}). Replacing the nine element groups by the single group of all atoms merges metal nodes, linker atoms and heteroatoms. The test error then rises by $35$--$54\%$ for the MOF Henry constants and uptakes of O$_2$ and N$_2$ and by $49\%$ for the CO$_2$ Henry constants, in each of the ten partitions, in line with the interaction of an adsorbed molecule with the particular atoms at the binding site. The four MOF diffusion targets change by $1$--$3\%$. In the porous polymer networks, merging the groups raises the error of CH$_4$ uptake at 65 bar by $18\%$ and leaves that at 1 bar within the spread of the partitions; in the zeolites, which consist of silicon and oxygen only, it leaves the error unchanged. The groups also record which elements a structure contains, so the rise for adsorption includes the loss of this information on composition (Section~\ref{sec:feature_analysis}).

The homological degree separates the kinds of motif, in the link of an atom as well as in the deletion. Degree zero tracks fragments and their closure into rings. Degree one tracks loops: the rings of the linkers at short lengths and, at longer ones, the windows, each of which stays open until the growing balls fill it \cite{krishnapriyan2021}. Degree two tracks closed shells. An enclosed void registers from the radius at which its windows close to the radius at which its interior fills \cite{krishnapriyan2021}, and the shell of neighbors around an atom closes once the voids bordering that atom have filled. Within the range of $t$ and the neighborhood of an atom, this degree therefore registers pockets and narrow cages and, through the closure of the shells, the atoms that line the pores (Fig.~\ref{fig:validation}d). Restricting the local descriptor to one degree shows which motif predicts a property best (Fig.~\ref{fig:ablation}c). Closed shells, in degree two, keep the highest accuracy for eight of the nine adsorption targets, although the loops of degree one are level with them within the spread of the partitions for O$_2$ uptake, CH$_4$ uptake at 65 bar and the zeolite Henry constant. For the four MOF diffusion targets, the loops of atoms that frame rings and windows are the best single motif, by a wide margin and in each of the ten partitions. Compared with the three degrees together, each single degree loses accuracy for the eleven targets of the MOFs and the porous polymer networks; for the two zeolite targets, the best single degree matches the three degrees within the spread of the partitions. Each single degree retains the resolution by element, so this comparison ranks the motifs, whereas the merging of the element groups above measures what chemical identity adds.

The range of $t$ locates this information in the structure (Fig.~\ref{fig:ablation}d). With the curves limited to bond distances, the accuracy falls for the thirteen targets, and it recovers as larger radii are included. Each target stays within $0.01$ of the final $R^2$ once the upper limit reaches a value between $3.0$ and $4.5$~\AA{} that depends on the target. This range holds the coordination shells, the closure of the shells of neighbors around most atoms of the MOFs and the zeolites, and the pockets and narrow cages whose windows close within it. Wide cages lie beyond it, and the shells around the atoms that line them are still open at the end of this range.

The winding rank complements the local features for transport (Fig.~\ref{fig:ablation}b, Table~\ref{tab:ablation}). When it is left out, the error of the four MOF diffusion targets grows by $4$--$6\%$, in each of the ten partitions, against less than $1\%$ for the adsorption of these gases, in line with transport along pathways that percolate across the crystal. Winding also contributes to CH$_4$ uptake in the porous polymer networks. The deletion and the winding describe the same pore space from two sides, the atoms that bound the pores and the paths that traverse them. Leaving out both increases the diffusion errors by $12$--$16\%$, about twice the sum of the two separate removals, so each recovers part of the transport information held by the other.

Across these ablations, adsorption in the MOFs is associated first with the chemical identity of node and linker atoms and, among the motifs, with closed shells, whereas diffusion, which changes little when the elements are merged, is associated with rings and windows and with the connection of the pores into channels. These are associations between parts of the description and the accuracy of prediction. They agree with the physical picture established by experiment and simulation, in which a molecule is adsorbed at the atoms that line a pore and its mobility is limited by the windows and channels along its path \cite{li2009,krishna2012,sharp2021}, and within that picture they identify the structural quantities from which each property can be predicted.

\subsection{Attribution of predictions to building units}
\label{sec:feature_analysis}
\begin{figure}[!htp]
\centering
\includegraphics[width=6.7in]{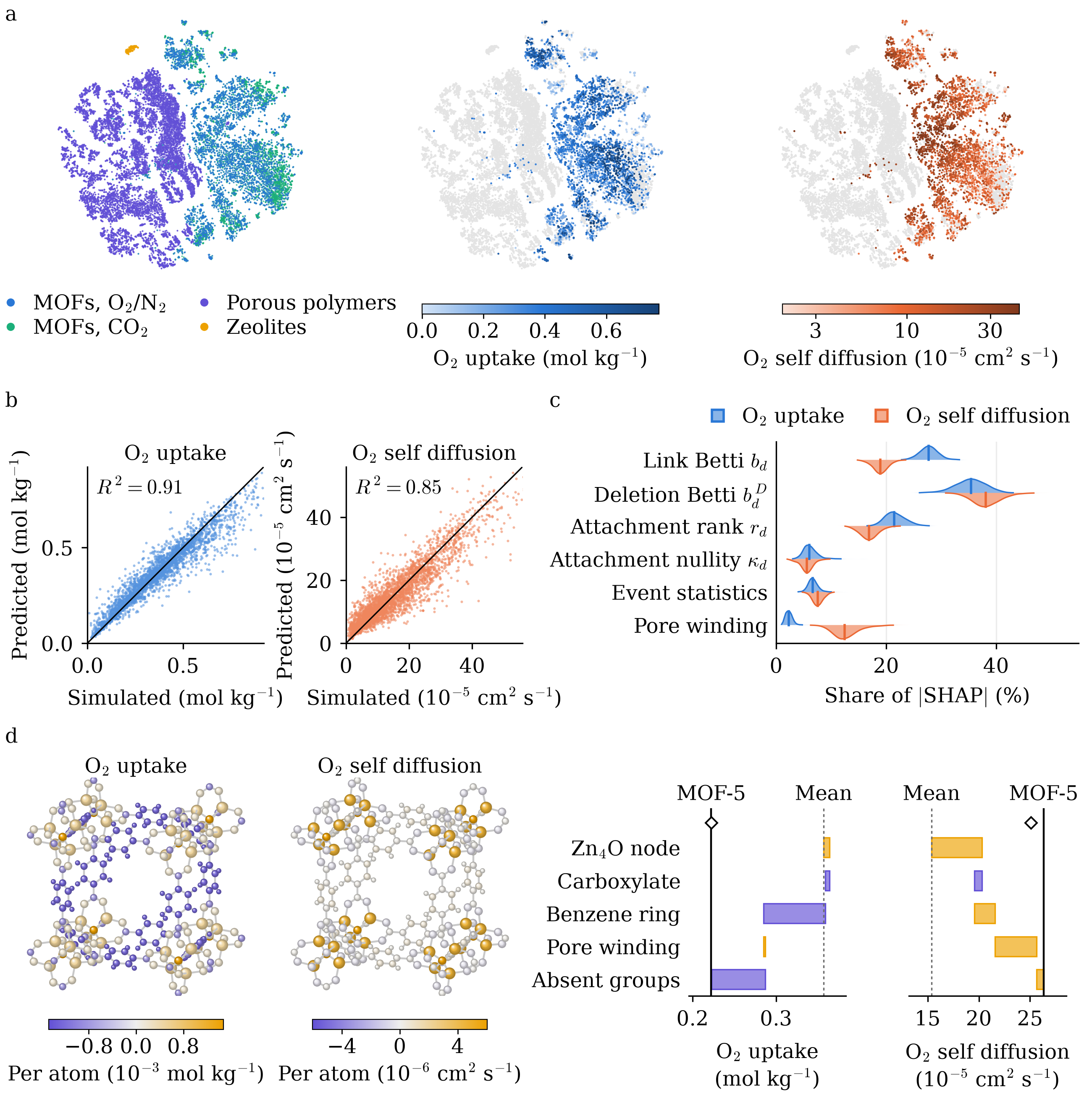}
\caption{Use of the features by the models for O$_2$ uptake and O$_2$ self diffusion at 1 bar. (a) Map of the 33,182 entries by t distributed stochastic neighbor embedding of the combined descriptors, colored by set of materials, by simulated O$_2$ uptake and by simulated O$_2$ self diffusion coefficient. Gray points lack the corresponding label. (b) Predicted against simulated values, with predictions averaged over the partitions in which a structure is in the test set. (c) Distributions over the test structures of the share of absolute Shapley additive explanations (SHAP) assigned to each family of features, for O$_2$ uptake (blue) and O$_2$ self diffusion (orange). Vertical markers indicate medians. (d) A single structure, MOF-5: attributions shared among the atoms of one cage, and their sums over the Zn$_4$O nodes, the carboxylate groups and the benzene rings, beside the shares of pore winding and of features that are zero in this structure (absent groups). Dashed lines mark the mean prediction of the model, solid lines the prediction for this structure and diamonds the simulated values. MOF, metal--organic framework.}
\label{fig:feature_analysis}
\end{figure}

The features were first examined apart from any model. A map of the 33,182 entries, obtained by t distributed stochastic neighbor embedding \cite{van2008} of the features alone, places materials of different composition in partly distinct regions (Fig.~\ref{fig:feature_analysis}a). Within the MOFs, O$_2$ uptake and O$_2$ self diffusion at 1 bar vary across the map in different patterns, and the predictions for both follow the values from molecular simulation (Fig.~\ref{fig:feature_analysis}b).

Feature attribution then shows which parts of the description the trained models use (Fig.~\ref{fig:feature_analysis}c). We summed the absolute Shapley additive explanations (SHAP) \cite{lundberg2017,lundberg2020} over families of features, the level at which the attributions of strongly correlated curve samples are stable, and expressed them as shares per test structure (Supporting Information, Section~S7). Most of the attribution for both properties is assigned to the three local objects. Among them, the deletion Betti numbers, which describe the surroundings of an atom, hold the largest share, more than a third. The link Betti numbers, which describe the coordination environments, and the attachment follow, and both carry more weight for uptake than for self diffusion. Periodic winding accounts for about 12\% of the attribution for self diffusion and 2\% for uptake, in agreement with its removal, which raises the error for diffusion and leaves that for uptake nearly unchanged.

Attribution and ablation measure different things. An attribution shows which features a trained model uses, and it is divided among features that hold overlapping information; an ablation shows what a part adds when the others are present. The attachment features illustrate the difference. The attachment ranks, the nullities and the event statistics together receive $30$ to $35\%$ of the attribution for the two properties, whereas their removal changes the error of both targets by less than $1\%$ (Table~\ref{tab:ablation}), which indicates that the remaining features supply most of the same information in their absence.

A single prediction can be traced to building units and channels, as Fig.~\ref{fig:feature_analysis}d shows for MOF-5, the example of Section~\ref{sec:mof5_topology}. The predicted O$_2$ self diffusion coefficient lies above the mean prediction of the model, and the features of the Zn$_4$O nodes, the winding of the pores and the benzene rings contribute positively. The predicted O$_2$ uptake lies below the mean, with negative contributions mainly from the benzene rings and from features that are zero in this structure. Most of these are curves of element groups that the structure lacks, such as nitrogen ($C_6$) and halogens ($C_3$). Since the curves of a group vanish whenever the group is absent, the trees also use them as an indicator of composition. The element groups thus convey chemical identity together with local topology, which agrees with the large rise in adsorption error when the groups are merged (Fig.~\ref{fig:ablation}b). The atomic contributions are attributions of features, shared among the atoms that generate each feature, and they describe how the trained models use the input.

\section{Conclusion}\label{sec:conclusion}
This work gives the structural role of an individual atom in a porous solid a mathematical definition, computed from the atomic positions, the lattice and the elements. An atom is a building block: the deletion is the framework without it, the link is its interface with neighboring atoms, and the attachment, measured by the rank and the kernel of the attachment map, records the gaps that the atom fills and the rings and cage walls that it completes. The periodic winding of the pores describes how they connect into channels across unit cells. The mathematical framework is that of LPCA \cite{he2026lpca}, the element groups are those of CSTL \cite{chen2025cstl}, and the dimensionality of channels is established in pore analysis \cite{willems2012zeo}. The contribution of this work is the application of LPCA to the atoms of periodic porous materials, over lengths from bonds to cage walls, and the chemical interpretation of the three objects in terms of coordination environments, linkers, rings, windows and cages. This interpretation agrees with independent analyses: the link of a metal atom recovers the coordination number at most sites, and the radii at which shells close and at which channels stop winding follow the cavity and pore limiting diameters of conventional pore analysis, shifted by an atomic radius because lengths are measured to atomic centers. To the extent shown by these comparisons, the description reproduces the conventional accounts of coordination and of pore geometry, and the attachment extends them: it distinguishes atoms with identical coordination environments by the part that each takes in the rings and cage walls of the framework.

The description separates the structural information behind the two properties central to storage and separation. Adsorption is associated with the chemistry of the building units and with the atoms that line the pores. Keeping metal nodes, linker atoms and heteroatoms apart is the largest single contribution to the prediction of Henry constants and uptakes in MOFs, and closed shells, which register pockets, narrow cages and the atoms lining the pores, are the best single motif for most adsorption targets. Diffusion, studied here for O$_2$ and N$_2$ in MOFs, is associated with the windows and channels that join the cages. Its prediction changes little when the elements are merged, loops are the best single motif for the diffusion targets, and the deletion, together with the winding of the pores across the lattice, holds the information on pathways.

The attachment adds to the link in a way that depends on the property and on the class of material. For the eight O$_2$ and N$_2$ targets, the deletion and the attachment add accuracy to the link in each of the ten partitions. Added to the link alone, the attachment improves the prediction of these eight targets, of the CO$_2$ Henry constants and of CH$_4$ uptake at 65 bar in each of the ten partitions. Within the complete description, it remains informative for most adsorption targets of the MOFs and the porous polymer networks, above all for CO$_2$, whereas for diffusion the deletion and the winding supply equivalent information, and for the zeolites it adds none. These statements concern predictive information: the ablations and attributions show which parts of a structure the models draw on. They agree with the established picture of adsorption at the atoms that line the pores and of transport through windows and channels, and the mechanisms behind them remain the subject of experiment and simulation.

These relations are relevant to design because each quantity refers to a part of the structure. A prediction can be traced to nodes, linkers and channels, and the associations found for the two properties suggest distinct design variables: the node and linker atoms that line the pores for adsorption, and the windows and directions of the channel system for transport. One representation with fixed model settings covers O$_2$ and N$_2$ adsorption and diffusion and CO$_2$ adsorption in MOFs, CH$_4$ storage in porous polymer networks and H$_2$ adsorption in zeolites. For O$_2$ and N$_2$, its scores are better than the values reported for the descriptor models and pretrained transformers of Table~\ref{tab:results}, which add pore descriptors, force field energy grids or pretraining; for the other sets, its errors are lower than those reported for a crystal graph network, and the pretrained ITT is more accurate for CO$_2$. Reference scores come from studies with their own partitions, whereas comparisons among variants of the feature set share partitions and model seeds. The construction is defined for any periodic arrangement of atoms. Because the input is the core structure and the model settings are common to the thirteen targets, the same procedure can be applied to further gases and classes of porous solids. The scope of the description is discussed in the Supporting Information (Section~S8). Further work will also include the use of the developed models and the same procedure to predict the binding of metal--ligand centers and metallopeptoid materials with organophosphates (OPs) for OP degradation.

\section{Methods}\label{sec:methods}
The description is built in four steps. The deletion and the link of a vertex are defined in a simplicial complex, and the algebra at that vertex splits into the same two parts, coupled by the attachment map (Section~\ref{sec:method_lpca}). The rank and the nullity of this map follow from Betti numbers (Section~\ref{sec:method_mv}). These quantities are evaluated at every atom of the periodic crystal (Section~\ref{sec:method_lpca_descriptor}), and the winding rank describes how the pores connect across unit cells (Section~\ref{sec:method_winding}).

\subsection{Datasets}\label{sec:method_data}

The main study uses the CoRE MOF 2019 set \cite{chung2019core}: eight labeled sets give the N$_2$ and O$_2$ Henry constants, uptakes and self diffusion coefficients of 5,595 distinct MOFs \cite{orhan2022} (Table~\ref{tab:method_data}). Three further sets, distributed with ITT \cite{chen2026itt}, extend the study to other targets and classes of materials: CO$_2$ Henry constants of CoRE MOF 2019 structures \cite{park2023}, CH$_4$ uptake of hypothetical porous polymer networks (hPPN) \cite{martin2014}, and H$_2$ adsorption at 77 K in pure silica zeolites of the International Zeolite Association (IZA) database \cite{sun2021}.

\subsection{Deletion, link and attachment}\label{sec:method_lpca}
A porous solid is assembled from blocks, and removing one block exposes three objects: the deletion, which is the framework with the block removed; the link, which is the interface between the block and its neighboring blocks; and the attachment, which is the way the block is joined to the deletion along that interface. For a finite simplicial complex $K$ with vertex set $V$ and a vertex $v\in V$, the deletion, the link and the star of $v$, which is the block together with the contacts it makes, are
\begin{equation}\label{eq:method_dls}
\begin{aligned}
D&=\dl_K(v)=\{\sigma\in K:v\notin\sigma\},\\
L&=\lk_K(v)=\{\sigma\in D:\sigma\cup\{v\}\in K\},\\
\st_K(v)&=\{\sigma\in K:\sigma\cup\{v\}\in K\}.
\end{aligned}
\end{equation}
The deletion holds the contacts among the other atoms, and the link holds the neighbors of $v$ with those contacts among them that close a simplex with $v$. The star is a cone on $L$ with apex $v$, so $\widetilde H_d(\st_K(v);\kk)=0$, and the complex is recovered by gluing the star to the deletion along the link,
\begin{equation}\label{eq:method_cover}
K=D\cup\st_K(v),\qquad D\cap\st_K(v)=L.
\end{equation}
Here $\widetilde H_d(-;\kk)$ denotes reduced homology over a field $\kk$ of the augmented chain complex, and $\widetilde\beta_d$ is the corresponding dimension. In particular, $\widetilde H_{-1}(\emptyset;\kk) = \kk$.

Localized persistent commutative algebra (LPCA) \cite{he2026lpca} shows that the deletion and the link are exactly the two parts into which the face ring of $K$ and its local cohomology modules split at a single vertex. Let $S=\kk[z_u:u\in V]$. The Stanley--Reisner ideal, the face ring and the vertex prime are
\begin{equation}\label{eq:method_SR}
\begin{aligned}
I_K&=\left\langle\prod_{u\in\sigma}z_u:\sigma\subseteq V,\ \sigma\notin K\right\rangle,\\
\kk[K]&=S/I_K,\qquad \mathfrak p_v=(z_u:u\in V\setminus\{v\})\subseteq S.
\end{aligned}
\end{equation}
The functors $H^q_{\mathfrak p_v}(-)$ are local cohomology with support in $\mathfrak p_v$. Put $S'=\kk[z_u:u\in V\setminus\{v\}]$ and $\mathfrak m_v=(z_u:u\in V\setminus\{v\})\subseteq S'$, and regard $\kk[D] = S'/I_D$ and $\kk[L] = S'/I_L$ as quotients of $S'$, allowing ghost vertices. A ghost vertex of $L$ is an element $u\in V\setminus\{v\}$ that is not a vertex of $L$, that is, a vertex of $K$ other than $v$ that is not adjacent to $v$; its variable $z_u$ lies in $I_L$.

\begin{theorem}[Deletion--link decomposition \cite{he2026lpca}]\label{thm:method_split}
For every $q\ge0$, there is an isomorphism of modules over $S'$ graded by $\Z^{V}$, via restriction of scalars,
\begin{equation}\label{eq:method_lpca_split}
\begin{aligned}
H^q_{\mathfrak p_v}(\kk[K])\cong{}&
H^q_{\mathfrak m_v}(\kk[D])\\
&\oplus\left(H^q_{\mathfrak m_v}(\kk[L])\otimes_{\kk}z_v\kk[z_v]\right).
\end{aligned}
\end{equation}
The first summand lies in degree zero with respect to $z_v$. The second occurs in every positive degree with respect to $z_v$.
\end{theorem}

Hochster's formula translates the two summands into topological terms. In the multidegree $(1;\mathbf 0)$, with exponent one in $z_v$ and zero in every other variable,
\begin{equation}\label{eq:method_hochster}
\left[H^{d+1}_{\mathfrak p_v}(\kk[K])\right]_{(1;\mathbf 0)}
\cong\widetilde H^d(L;\kk),\qquad
\dim_{\kk}\left[H^{d+1}_{\mathfrak p_v}(\kk[K])\right]_{(1;\mathbf 0)}
=\widetilde\beta_d(L).
\end{equation}
In the multidegree $(0;\mathbf 0)$, whose exponents are all zero, Hochster's formula applied to the first summand of Equation~\eqref{eq:method_lpca_split} with $q=d+1$ gives $\widetilde H^d(D;\kk)$, of dimension $\widetilde\beta_d(D)$. The two summands thus hold the reduced cohomology of the deletion and of the link. They are coupled by multiplication by $z_v$, which on these multidegrees is the restriction map
\begin{equation}\label{eq:method_mu}
\mu_{v,d}:\widetilde H^d(D;\kk)\longrightarrow\widetilde H^d(L;\kk)
\end{equation}
induced by $L\hookrightarrow D$, the attachment morphism of LPCA \cite{he2026lpca}. Over a field, the dual map is the homology map induced by this inclusion,
\begin{equation}\label{eq:method_iota}
\iota_{v,d}:\widetilde H_d(L;\kk)\longrightarrow\widetilde H_d(D;\kk),
\qquad \operatorname{rank}\iota_{v,d}=\operatorname{rank}\mu_{v,d}.
\end{equation}
We use $\iota_{v,d}$ and refer to it as the attachment map; its rank and its nullity are the attachment rank and the attachment nullity. The map sends each motif of the interface into the deletion, and it is the map of the Mayer--Vietoris sequence of the decomposition in Equation~\eqref{eq:method_cover}. The nullity of $\iota_{v,d}$ equals the dimension of the cokernel of $\mu_{v,d}$.

For each homological degree $d$, four numbers are recorded,
\begin{equation}\label{eq:method_brk}
b_d=\widetilde\beta_d(L),\qquad
b^{D}_d=\widetilde\beta_d(D),\qquad
r_d=\operatorname{rank}\iota_{v,d},\qquad
\kappa_d=\dim_{\kk}\ker\iota_{v,d}=b_d-r_d.
\end{equation}
The Betti numbers $b_d$ and $b^{D}_d$ are the dimensions of the link summand in multidegree $(1;\mathbf 0)$ and of the deletion summand in multidegree $(0;\mathbf 0)$ of Equation~\eqref{eq:method_lpca_split}, in cohomological degree $d+1$. The rank $r_d$ counts the independent classes of the link that remain nonzero in $D$, and the nullity $\kappa_d$ counts those that become boundaries there. When $K=K_t$ varies with a parameter $t$, the four numbers become curves in $t$. They are the diagonal summaries, at the multidegrees above, of the persistence modules of the two summands and of the attachment that couples them, whose general theory is developed in ref.~\cite{he2026lpca}.

\begin{figure}[!htp]
\centering
\definecolor{cstar}{HTML}{EB6834}\definecolor{clink}{HTML}{2A78D6}\definecolor{cdel}{HTML}{8A8A8A}
\tikzset{vx/.style={circle,fill=black,inner sep=1.6pt},lv/.style={circle,fill=clink,inner sep=1.6pt},
         dv/.style={circle,fill=cdel,inner sep=1.4pt},se/.style={cstar,line width=1.4pt},
         le/.style={clink,line width=1.8pt},de/.style={cdel,line width=1.1pt}}
\begin{tabular}{@{}cccc@{}}
\begin{tikzpicture}[scale=0.95]
 \coordinate (v) at (0,0); \coordinate (a) at (-1,0.8); \coordinate (b) at (1,0.8);
 \coordinate (c) at (-0.6,1.8); \coordinate (d) at (0.6,1.8);
 \draw[de] (a)--(c)--(d)--(b); \draw[se] (v)--(a) (v)--(b);
 \node[dv] at (c){}; \node[dv] at (d){}; \node[lv] at (a){}; \node[lv] at (b){};
 \node[vx,label=below:{$v$}] at (v){};
\end{tikzpicture} &
\begin{tikzpicture}[scale=0.95]
 \coordinate (v) at (0,0); \coordinate (a) at (-0.9,0.6); \coordinate (b) at (0.9,0.6);
 \draw[de] (a)--(-1.5,1.5) (a)--(-0.5,1.6) (b)--(1.5,1.5) (b)--(0.5,1.6);
 \draw[se] (v)--(a) (v)--(b);
 \foreach \p in {(-1.5,1.5),(-0.5,1.6),(1.5,1.5),(0.5,1.6)} \node[dv] at \p{};
 \node[lv] at (a){}; \node[lv] at (b){}; \node[vx,label=below:{$v$}] at (v){};
\end{tikzpicture} &
\begin{tikzpicture}[scale=0.95]
 \coordinate (v) at (0,0.8); \coordinate (a) at (1,0.8); \coordinate (b) at (0,1.8);
 \coordinate (c) at (-1,0.8); \coordinate (d) at (0,-0.2);
 \fill[cstar!18] (a)--(b)--(c)--(d)--cycle;
 \draw[se] (v)--(a) (v)--(b) (v)--(c) (v)--(d);
 \draw[le] (a)--(b)--(c)--(d)--cycle;
 \foreach \p in {a,b,c,d} \node[lv] at (\p){};
 \node[vx,label={[xshift=5pt,yshift=-2pt]below:{$v$}}] at (v){};
\end{tikzpicture} &
\begin{tikzpicture}[scale=0.95]
 \coordinate (v) at (0,1.95); \coordinate (w) at (0,-0.35);
 \coordinate (a) at (1.1,0.8); \coordinate (b) at (0.4,1.08); \coordinate (c) at (-1.1,0.8); \coordinate (d) at (-0.4,0.52);
 \fill[cdel!22] (a)--(d)--(c)--(w)--cycle; \fill[cstar!18] (a)--(d)--(c)--(v)--cycle;
 \draw[de] (w)--(a) (w)--(c) (w)--(d); \draw[de,dashed] (w)--(b);
 \draw[se] (v)--(a) (v)--(c) (v)--(d); \draw[se,dashed] (v)--(b);
 \draw[le] (a)--(d)--(c); \draw[le,dashed] (c)--(b)--(a);
 \foreach \p in {a,b,c,d} \node[lv] at (\p){};
 \node[dv,label=below:{$w$}] at (w){}; \node[vx,label=above:{$v$}] at (v){};
\end{tikzpicture}\\[2pt]
{\small(a) ring} & {\small(b) bridge} & {\small(c) open loop} & {\small(d) cage wall}\\
{\small $b_0=1,\ r_0=0,\ \kappa_0=1$} & {\small $b_0=1,\ r_0=1,\ \kappa_0=0$} &
{\small $b_1=1,\ r_1=1,\ \kappa_1=0$} & {\small $b_1=1,\ r_1=0,\ \kappa_1=1$}
\end{tabular}
\caption{The attachment of a block in four small complexes. The vertex $v$ is black, the star orange, the link blue and the rest of the deletion gray. In (d) the surface of a square bipyramid is drawn in perspective, with hidden edges dashed. Within each pair, (a, b) and (c, d), the links are identical while the deletions, the attachment rank $r_d$, and the attachment nullity $\kappa_d$ differ.}
\label{fig:toy}
\end{figure}
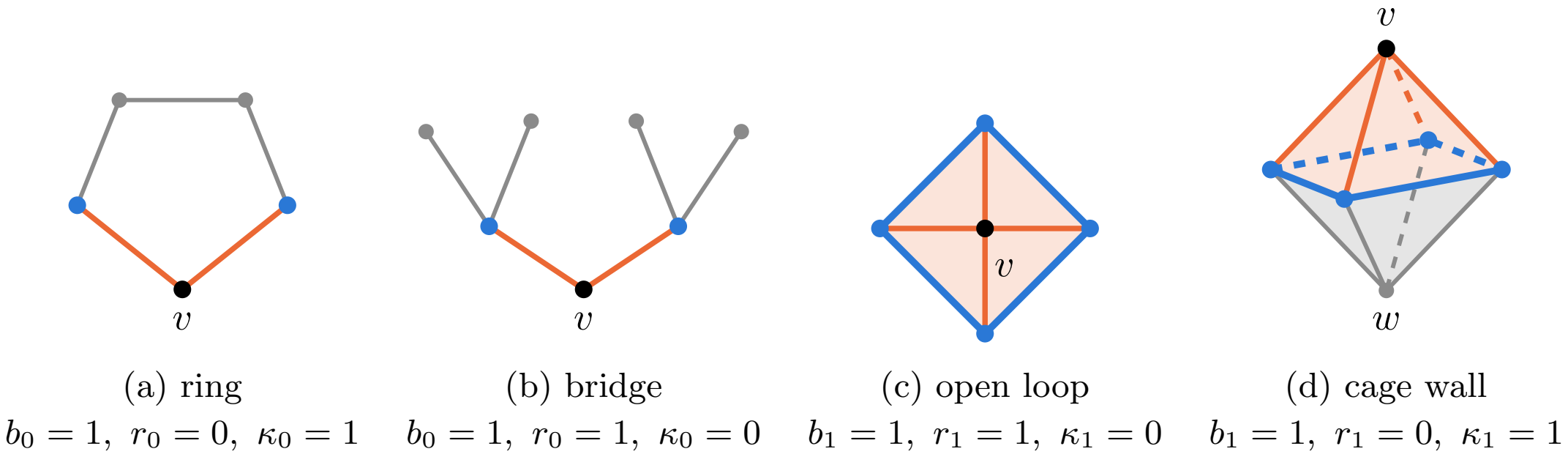

\begin{example}\label{ex:method_toy}
Figure~\ref{fig:toy} shows two pairs of complexes. Within a pair the link of $v$ is unchanged and the deletion differs. In (a) and (b) the link is two points, so $b_0=1$. In (a) the deletion joins the two points by a path, the class of the link becomes a boundary in $D$, and $r_0=0$, $\kappa_0=1$: attaching $v$ closes a ring. In (b) the two points lie in different components of $D$, so $r_0=1$, $\kappa_0=0$: $v$ is the only bridge joining two fragments. In (c) and (d) the link is a square encircling $v$, so $b_1=1$. In (c) the deletion is the square alone and the loop stays open, so $r_1=1$, $\kappa_1=0$: attaching $v$ fills the opening. In (d) a second vertex $w$ caps the square, so $r_1=0$, $\kappa_1=1$: attaching $v$ completes a closed shell, and $v$ sits on the wall of an enclosed void. In a porous solid, the four cases are an atom in a ring, an atom that joins two fragments, an atom at the center of an open ring of neighbors and an atom on the wall of a cage. These values follow from the homology of $L$, $D$ and $K$.
\end{example}

\subsection{Computation of the attachment}\label{sec:method_mv}
The attachment ranks and nullities follow from Betti numbers alone, by the Mayer--Vietoris sequence of the decomposition in Equation~\eqref{eq:method_cover}, a standard argument. Let $a_d$ be the rank of $\widetilde H_d(D)\to\widetilde H_d(K)$.

\begin{proposition}\label{prop:method_mv}
For every $d \geq -1$ for which the groups are defined,
\begin{equation}\label{eq:method_mv}
\widetilde\beta_d(L)=r_d+\kappa_d,\qquad
\widetilde\beta_d(D)=r_d+a_d,\qquad
\widetilde\beta_d(K)=a_d+\kappa_{d-1},
\end{equation}
and $\kappa_2=0$ when $K$ is a simplicial complex embedded in $\R^3$.
\end{proposition}
The proof is given in the Supporting Information (Section~S2). Eliminating $a_d$ gives the balance of the attachment,
\begin{equation}\label{eq:method_balance}
\widetilde\beta_d(K)=\widetilde\beta_d(D)-r_d+\kappa_{d-1}.
\end{equation}
When the block is attached, the complex loses the $r_d$ motifs of degree $d$ whose gaps the block fills, and it gains $\kappa_{d-1}$ motifs of degree $d$ that the block completes: a ring for each unit of $\kappa_0$ and an enclosed cavity for each unit of $\kappa_1$. Starting from $\kappa_2=0$ and taking $d=2,1,0$ in turn,
\begin{equation}\label{eq:method_recurrence}
r_d=\widetilde\beta_d(L)-\kappa_d,\qquad a_d=\widetilde\beta_d(D)-r_d,\qquad \kappa_{d-1}=\widetilde\beta_d(K)-a_d .
\end{equation}
The reduced Betti numbers of $L$, $D$ and $K$ thus determine the attachment ranks and nullities. The last step returns $\kappa_{-1}=1$ when $v$ is an isolated vertex and $K$ has other vertices, and $\kappa_{-1}=0$ otherwise.

\subsection{Local descriptor of a periodic framework}\label{sec:method_lpca_descriptor}
To evaluate these quantities in a crystal, let $\mathbf p_1,\ldots,\mathbf p_n\in\mathbb R^3$ be the atomic positions in a unit cell, with lattice $\Lambda=\sum_{j=1}^{3}\mathbb Z\mathbf a_j$ and volume $V_{\mathrm{cell}}=|\det(\mathbf a_1,\mathbf a_2,\mathbf a_3)|$. The periodic set of atoms is $\mathcal P=\{\mathbf p_i+\boldsymbol\lambda:1\le i\le n,\ \boldsymbol\lambda\in\Lambda\}$. The Delaunay triangulation of this set is equipped with the alpha filtration
\begin{equation}\label{eq:method_Kt}
\mathcal K_t=\{\sigma\in\Del(\mathcal P):\alpha(\sigma)\le t\},
\end{equation}
where $\alpha(\sigma)$ is the smallest radius at which the simplex $\sigma$ appears when balls of a common radius grow from the atomic centers \cite{edelsbrunner1994alpha}. 

For each atom $\mathbf p_i$ of the unit cell, the three objects are taken in the complex induced on its periodic neighborhood,
\begin{equation}\label{eq:method_local_complex}
\begin{aligned}
B_R(\mathbf p_i)&=\{\mathbf x\in\mathcal P:\|\mathbf x-\mathbf p_i\|\le R\},\\
K_{i,t}^{R}&=\mathcal K_t[B_R(\mathbf p_i)],\\
L_{i,t}^{R}&=\lk_{K_{i,t}^{R}}(\mathbf p_i),\qquad D_{i,t}^{R}=\dl_{K_{i,t}^{R}}(\mathbf p_i).
\end{aligned}
\end{equation}
We use $R=12$~\AA{} and $t=0,0.1,\ldots,6.0$~\AA{}. The homology is computed over $\mathbb F_{11}$ with GUDHI \cite{gudhi}. Since $R\ge 2t$ on this range, the link in the local complex equals the link in the full periodic alpha complex, and $R$ sets the extent of the structure that enters the deletion: the cage walls and windows within $12$~\AA{} of the atom. At a given $t$, we record the Betti numbers of the link and of the deletion and the ranks and nullities of the attachment,
\begin{equation}\label{eq:method_q}
\mathbf q_i(t)=\big(b_{i,0},b_{i,1},b_{i,2},b^{D}_{i,0},b^{D}_{i,1},b^{D}_{i,2},r_{i,0},r_{i,1},r_{i,2},\kappa_{i,0},\kappa_{i,1}\big)(t).
\end{equation}
The descriptor thus contains both summands of the deletion--link decomposition (Theorem~\ref{thm:method_split}) and the map that couples them: the surroundings of the atom with the atom removed, whose fragments, open rings and windows, and closed cages exist without that atom; the coordination environment of the atom; and the attachment that joins the two (Fig.~\ref{fig:toy}).

Following the categories of CSTL \cite{chen2025cstl}, atoms are assigned to the groups $C_0,\ldots,C_8$, with a further group $C_{\mathrm{all}}$ of all atoms (Table~\ref{tab:element_categories}). For the atoms $\mathcal I_g$ of the unit cell in group $g$, each curve is summed as
\begin{equation}\label{eq:method_aggregation}
Q_{g,q}(t)=\frac{1000}{V_{\mathrm{cell}}}\sum_{i\in\mathcal I_g}q_i(t),\qquad g\in\mathcal G=\{C_0,\ldots,C_8,C_{\mathrm{all}}\},
\end{equation}
which expresses it per $1000$~\AA$^3$ of the unit cell, as the density of atoms in a given structural part. The curves are supplemented by the first and the last value of $t$ at which each attachment rank or nullity of an atom is positive, that is, where the atom begins and ceases to fill a gap or to complete a motif. The summaries of these values and the numerical details are given in the Supporting Information (Section~S3).

\subsection{Periodic winding of the pore graph}\label{sec:method_winding}
The connectivity of a pore between unit cells is a property of the periodic crystal as a whole, and it is described by a graph of the voids. The vertices of this graph are the Delaunay tetrahedra modulo lattice translations, the pockets enclosed by four neighboring atoms, and the edges join tetrahedra that share a triangular face, the window connecting two pockets. Each tetrahedron and each face carries an alpha value, the radius of the largest sphere that the pocket holds or that the window lets pass while enclosing no atomic center. At threshold $\eta$, the graph $G_\eta$ keeps a tetrahedron $\tau$ and a shared face $f$ when
\begin{equation}\label{eq:method_superlevel}
\alpha(\tau)>\eta,\qquad\alpha(f)>\eta,
\end{equation}
that is, it keeps the pockets that hold a sphere of radius $\eta$ and the windows through which such a sphere can move from one pocket to the next. Whereas the local descriptor grows the solid ($\alpha\le t$), the pore graph keeps the voids ($\alpha>\eta$). An oriented edge of the graph is labeled by a lattice shift $\boldsymbol\delta(e)\in\mathbb Z^3$. For a closed walk $\gamma$, the signed sum of the shifts is the net translation,
\begin{equation}\label{eq:method_w}
\omega_\eta([\gamma])=\sum_{e\in\gamma}\varepsilon_e\boldsymbol\delta(e)\in\mathbb Z^3,\qquad\varepsilon_e\in\{-1,1\}.
\end{equation}
A cycle with zero translation closes inside the crystal, as inside a cage, whereas a cycle with nonzero translation leads to a periodic copy of the starting pocket, as along a channel. For each connected component $C$, the image of $\omega_\eta$ generates a subgroup $W_\eta(C)\subseteq\mathbb Z^3$, whose rank $\nu_\eta(C)$ is the number of independent lattice directions reached by the cycles of that component, which is the periodicity of the net that the component represents \cite{eon2005}. We summarize the graph by
\begin{equation}\label{eq:method_eta_k}
\nu_{\max}(\eta)=\max_{C\in\pi_0(G_\eta)}\nu_\eta(C),\qquad
\eta_k^\star=\sup\{\eta:\nu_{\max}(\eta)\ge k\},\quad k=1,2,3.
\end{equation}
Thus $\nu_{\max}$ distinguishes isolated cages from channels that run in one, two or three independent directions, and $\eta_k^\star$ is the radius of the largest sphere that can cross the crystal in at least $k$ independent directions while enclosing no atomic center. The alpha values and the features of the winding descriptor are defined in the Supporting Information (Section~S4).

\subsection{Machine learning and statistics}\label{sec:method_ml}
A separate gradient boosted decision tree model \cite{friedman2001} is trained on the $p=7{,}460$ features per adsorption or diffusion property. Each model has $10{,}000$ trees with learning rate $0.005$, maximum depth $7$, subsampling fraction $0.5$ and $\sqrt{p}$ candidate features at each split. These hyperparameters are those published for the CSCA model \cite{khaemba2026csca}; they were adopted unchanged and are common to the thirteen targets and to the variants of the feature set. Features and targets enter the model in their original units. For a target, ten random partitions, drawn with different seeds, place $80\%$ of the structures in the training set and $10\%$ in the test set, matching the 8:1:1 partition sizes of the reference studies. The remaining $10\%$ is held out. Because the hyperparameters are fixed in advance, a model is fitted on the training set alone and scored once on the test set. Per partition, ten models with different random seeds are trained, which gives 100 models per target. Predictions are scored by the coefficient of determination $R^2$ (Supporting Information, Section~S8), the root mean square error and the mean absolute error; Table~\ref{tab:results} lists the metrics available for each reference study. Results are reported as the mean over the 100 models and the standard deviation of the ten partition means. The ablations use the same hyperparameters, partitions and model seeds, so the comparisons are paired by partition, and $P$ values are from the exact Wilcoxon signed rank test \cite{wilcoxon1945}, two sided, on the ten paired values of $R^2$. The protocols of the ablations and of the feature attribution are given in the Supporting Information (Sections~S6 and S7).

\section*{Data availability}
The CoRE MOF 2019 O$_2$ and N$_2$ data are from ref.~\cite{orhan2022}; the CO$_2$, hPPN and IZA zeolite data are those distributed with ref.~\cite{chen2026itt} and originate from refs.~\cite{park2023,martin2014,sun2021}. The crystal structures and labels of the four sets, the computed descriptors with 7,460 features for each of the 33,182 entries, and the test predictions of the 1,300 models will be made publicly available at \url{https://github.com/CSCA-MOFs/lpca-porous} upon publication.

\section*{Code availability}
The code that computes the local and winding descriptors, trains the models and produces Table~\ref{tab:results} will be made publicly available at \url{https://github.com/CSCA-MOFs/lpca-porous} under the MIT License upon publication. The repository reproduces Table~\ref{tab:results} from the stored test predictions, the predictions from the stored descriptors and the descriptors from the crystal structures.

\section*{Acknowledgments}

This work was supported in part by the University of Georgia and Georgia Research Alliance. C.-L. C. and G.-W. W. also acknowledge financial support from DOE, Office of Science, BES under an award FWP 84274 at Pacific Northwest National Laboratory (PNNL) for the development of machine learning models. The development of machine learning models and procedure suitable for predicting the binding with organophosphates (OPs) was supported by the Defense Threat Reduction Agency (Project CB11713). PNNL is a multiprogram national laboratory operated for the Department of Energy by Battelle under Contract DE-AC05-76RL01830.

\bibliographystyle{unsrtnat}
\bibliography{refs}
\end{document}